\documentclass[11pt]{amsart}
\usepackage[T1,OT1]{fontenc}
\DeclareTextCommand{\k}{OT1}[1]{{\fontencoding{T1}\selectfont\k{#1}}}
\DeclareTextCommand{\dj}{OT1}{{\fontencoding{T1}\selectfont\dj}}
\DeclareTextCommand{\DJ}{OT1}{{\fontencoding{T1}\selectfont\DJ}}
\DeclareTextCommand{\dh}{OT1}{{\fontencoding{T1}\selectfont\dh}}
\DeclareTextCommand{\DH}{OT1}{{\fontencoding{T1}\selectfont\DH}}
\DeclareTextCommand{\th}{OT1}{{\fontencoding{T1}\selectfont\th}}
\DeclareTextCommand{\TH}{OT1}{{\fontencoding{T1}\selectfont\TH}}
\DeclareTextCommand{\ng}{OT1}{{\fontencoding{T1}\selectfont\ng}}
\DeclareTextCommand{\NG}{OT1}{{\fontencoding{T1}\selectfont\NG}}
\usepackage[a4paper,top=3cm,bottom=3cm,left=2.5cm,right=2.5cm]{geometry}
\usepackage{amssymb,mathtools,bm,graphicx,microtype}
\usepackage[shortlabels]{enumitem}
\usepackage{tikz,tikz-cd}
\usepackage[dvipsnames]{xcolor}
\usepackage[colorlinks=true,citecolor=red,linkcolor=blue,urlcolor=blue]{hyperref}
\hypersetup{pdftitle={K-unstable varieties with large alpha-invariants},pdfauthor={Jihao Liu and Xian Wu}}
\numberwithin{equation}{section}
\theoremstyle{plain}
\newtheorem{thm}{Theorem}[section]
\newtheorem{lem}[thm]{Lemma}
\newtheorem{prop}[thm]{Proposition}
\newtheorem{cor}[thm]{Corollary}

\theoremstyle{definition}
\newtheorem{defn}[thm]{Definition}

\newtheorem{rem}[thm]{Remark}

\newtheorem{ques}[thm]{Question}

\newcommand{\bA}{\mathbb{A}}

\newcommand{\Center}{\operatorname{center}}

\newcommand{\coeff}{\operatorname{coeff}}

\newcommand{\Diff}{\operatorname{Diff}}

\newcommand{\lct}{\operatorname{lct}}

\newcommand{\mult}{\operatorname{mult}}

\newcommand{\Nklt}{\operatorname{Nklt}}

\newcommand{\Oo}{\mathcal{O}}

\newcommand{\Pp}{{\mathbb {P}}}
\newcommand{\proj}{\operatorname{Proj}}

\newcommand{\Qq}{\mathbb{Q}}

\newcommand{\Rr}{\mathbb{R}}

\newcommand{\Supp}{\operatorname{Supp}}

\newcommand{\vol}{\operatorname{vol}}

\newcommand{\ZZ}{\mathbb{Z}}

\title{K-unstable varieties with large alpha-invariants}
\author{Jihao Liu}
\address{School of Mathematical Sciences, Peking University, No. 5 Yiheyuan Road, Haidian District, Beijing 100871, China}
\address{Beijing International Center for Mathematical Research, Peking University, No. 5 Yiheyuan Road, Haidian District, Beijing 100871, China}
\email{liujihao@math.pku.edu.cn}
\author{Xian Wu}
\address{School of Mathematical Sciences, Capital Normal University, No. 105 West Third Ring North Road, Haidian District, Beijing 100048, China}
\email{scalarscales@gmail.com}
\date{\today}

\begin{document}

\begin{abstract}
We answer a question of Liu and Zhuang on the sharpness of Tian's criterion for K-stability:
for any integer $n\geq 2$, there exists a K-unstable $\mathbb{Q}$-Fano hypersurface $X$ of dimension $n$ in a weighted projective space such that $\alpha(X)\in \left( \frac{n-1}{n},\frac{n}{n+1}\right) $.
\end{abstract}

\maketitle
\tableofcontents

\section{Introduction}\label{sec:intro}

We work over the field of complex numbers $\mathbb C$.

Tian introduced the alpha invariant of a Fano manifold and proved that a Fano manifold $X$ of dimension $n$ with $\alpha(X)>\frac{n}{n+1}$ admits a K\"ahler--Einstein metric \cite{Tia87}.
Demailly and Koll\'ar extended Tian's criterion to Fano orbifolds \cite{DK01}.
In algebraic terms, the alpha invariant of a pair $(X,\Delta)$, equipped with a big $\Qq$-Cartier divisor $L$, is
$$
\alpha(X,\Delta;L)=\inf_{0\leq D\sim_{\Qq}L}\lct(X,\Delta;D),
$$
where the log canonical threshold
$$
\lct(X,\Delta; D)=\sup\left\{c>0 \mid (X,\Delta+cD)\text{ is log canonical}\right\}.
$$
In particular, when $(X,\Delta)$ is a log Fano pair, $\alpha(X,\Delta):=\alpha(X,\Delta;-K_X-\Delta)$, $\alpha(X):=\alpha(X,0)$, and $\lct(X;D):=\lct(X,0;D)$.
Blum and Jonsson characterized the $\alpha$-invariant in terms of valuations of prime divisors over $X$ \cite{BJ20} (see Theorem~\ref{thm:BJ}).

Let $X$ be a $\Qq$-Fano variety of dimension $n$.
Odaka and Sano proved that $\alpha(X)>\frac{n}{n+1}$ (resp. $\alpha(X)\geq\frac{n}{n+1}$) implies that $X$ is K-stable (resp. K-semistable) \cite[Theorem~1.4]{OS12}.
Fujita proved that a Fano manifold $X$ of dimension $n\geq 2$ with $\alpha(X)=\frac{n}{n+1}$ is K-stable \cite[Theorem~1.3]{Fuj19a}.
Conversely, Fujita and Odaka proved that if $X$ is K-semistable, then $\alpha(X)\geq\frac{1}{n+1}$ \cite[Theorem~3.5]{FO18}.
In addition, Jiang proved that $\alpha(X)=\frac{1}{n+1}$ if and only if $X\cong\mathbb{P}^n$ for K-semistable Fano manifolds \cite[Theorem~1.2]{Jia17}, and conjectured that a K-semistable Fano manifold $X$ of dimension $n$ satisfies $\alpha(X)<\frac1n$ if and only if $X\cong\mathbb{P}^n$ \cite[Conjecture~1.1]{Jia17}.
For smooth del Pezzo surfaces $X$, in \cite[Theorem~1.7]{Che08}, a case-by-case computation yields
$$
\alpha(X) \in \left\{1,\frac{5}{6},\frac{3}{4},\frac{2}{3},\frac{1}{2},\frac{1}{3}\right\}.
$$
It follows that Jiang's conjecture holds for $n=2$.
More generally, if worse singularities are allowed, some $\alpha$-invariants were known in \cite{Che08,Che09,CPS10,CK14,KP15}.

Liu and Zhuang posed Question~\ref{ques:LZ22} by relaxing the smoothness assumption in Jiang's conjecture.

\begin{ques}[{\cite[Question~1.6]{LZ22}}]\label{ques:LZ22}
Let $n\geq 2$ be an integer.
\begin{enumerate}[(i)]
\item Does there exist a K-semistable $\Qq$-Fano variety $X$ of dimension $n$ such that
$$
\frac{1}{n+1}<\alpha(X)<\frac{1}{n}?
$$
\item Does there exist a K-unstable $\Qq$-Fano variety $X$ of dimension $n$ such that
$$
\frac{n-1}{n}<\alpha(X)<\frac{n}{n+1}?
$$
\end{enumerate}
\end{ques}

For the boundary cases of Question~\ref{ques:LZ22}(i) and (ii), examples are constructed in \cite[Propositions~5.2 and~5.5]{LZ22}: when $n=4$ or $n\ge 7$, there exists a degree $n+1$ hypersurface $X\subset\Pp^{n+1}$ with an isolated singularity satisfying $\alpha(X)=\frac{n}{n+1}$, which is K-semistable but not K-stable.
For integers $e\ge 2$ and $n\ge 10+e^2$, there exists a complete intersection $X\subset \Pp^{n+2}$ of degrees $e$ and $n+2-e$ satisfying $\alpha(X)=1-\frac{1}{n+2-e}$, which is K-unstable.

Question~\ref{ques:LZ22}(i) has been answered positively.
Liu and Zhu constructed, for any $n\geq 2$, a K-semistable (equivalently, K-polystable in the toric setting) toric $\Qq$-Fano variety $X$ of dimension $n$ with $\alpha(X)=\frac{2}{2n+1}$ \cite[Theorem~1.4]{LZ26}.
Wu proved that any rational number in $[\frac{1}{n+1},\frac{1}{2}]$ is the alpha invariant of a K-semistable toric $\Qq$-Fano variety of dimension $n$ \cite[Theorem~1.2]{Wu26}, and explained that examples satisfying Question~\ref{ques:LZ22}(ii) cannot be toric \cite[Remark~2.4]{Wu26}.
In this paper, we construct some examples, all hypersurfaces in weighted projective spaces, which answer Question~\ref{ques:LZ22}(ii) positively for any dimension $n\geq 2$.

\begin{thm}\label{thm:main}
For $n \geq 2$, there exists a K-unstable $\Qq$-Fano variety $X$ of dimension $n$ such that
$$
\alpha(X)\in \left(\frac{n-1}{n},\frac{n}{n+1}\right).
$$
\end{thm}

We give explicit examples in each dimension below.

\begin{thm}\label{thm:main-ge4}
For $n \geq 4$, there exists a K-unstable $\Qq$-Fano variety $X$ of dimension $n$ such that
$$
\alpha(X)=\frac{2n-1}{2n+1}\in \left(\frac{n-1}{n},\frac{n}{n+1}\right),
\qquad
\delta(X)=\frac{n+1}{n}\cdot\frac{2n-1}{2n+1}.
$$
\end{thm}

\begin{thm}\label{thm:main-2}
There exists a K-unstable $\Qq$-Fano surface $X$ such that
$$
\alpha(X)=\frac{5}{8}\in \left(\frac{1}{2},\frac{2}{3}\right),
\qquad
\delta(X)\in \left[\frac{15}{16},\frac{105}{106}\right].
$$
\end{thm}

\begin{thm}\label{thm:main-3}
There exists a K-unstable $\Qq$-Fano threefold $X$ such that
$$
\alpha(X)=\frac{7}{10}\in \left(\frac{2}{3},\frac{3}{4}\right),
\qquad
\delta(X)=\frac{14}{15}.
$$
\end{thm}

\subsection*{Sketch of the proof}

Each example is a hypersurface $X=(xf=G)$ in a weighted projective space, where $f$ and $G$ do not involve the coordinate $x$.
Let $p\in X$ be the point at which all coordinates except $x$ vanish, and let $D\geq 0$ be a $\Qq$-divisor with $D\sim_\Qq-K_X$.

The alpha invariant of $X$ is computed at $p$.
A weighted blow-up of $X$ at $p$ extracts a prime divisor $E$ such that $(E,\Diff_E(0))$ is a weighted projective space with the boundary $(1-\frac{1}{g})S$ for a quasi-smooth hypersurface $S$ and an integer $g\geq 2$, or $\Pp^1$ with the boundary $\frac{7}{8}P_\infty+\frac{1}{2}P_0+\frac{1}{2}P_1$ in the case of the surface (Propositions~\ref{prop:plt-3,4} and~\ref{prop:plt-2}).
We have $\alpha(E,\Diff_E(0))\geq 1$ (Corollary~\ref{cor:alpha-W} and Propositions~\ref{prop:plt-2} and~\ref{prop:alphaW-3}), so $E$ computes $\alpha_p(X)$ and $\delta_p(X)$ (Proposition~\ref{prop:local}).
Both are computed from the weights of the blow-up (Proposition~\ref{prop:compute}), and
$$
\alpha_p(X)=\frac{A_X(E)}{T_X(E)}\in\Big(\frac{n-1}{n},\frac{n}{n+1}\Big)\quad\text{and}\quad\delta_p(X)=\frac{A_X(E)}{S_X(E)}<1.
$$
Hence $X$ is K-unstable (Theorem~\ref{thm:FL-criterion}).

It remains to show that $(X,\alpha_p(X)D)$ is lc away from $p$.
Forgetting $x$ defines a morphism $\mu$ from $X\setminus\{p\}$ to a weighted projective space $\Pp$ with $K_{X\setminus\{p\}}=\mu^*(K_\Pp+C)$, where $C=(f=0)\subset\Pp$ (Propositions~\ref{prop:klt-4}, \ref{prop:klt-2}, and~\ref{prop:klt-3}).
Near $F=(f=0)\subset X$, inversion of adjunction along $C$ reduces the log canonicity of $(X,\alpha_p(X)D)$ to two bounds on $C$: one for the divisor of $G$ and one for the divisor of any homogeneous section on $C$ (Proposition~\ref{prop:lc-F-4}).
For $n\geq 3$, $C$ is a cone over $S$, and the second bound is obtained by degenerating the section to the leading term in the direction of the cone (Lemmas~\ref{lem:theta/d} and~\ref{lem:theta/d-3}).
Away from $F$, $\mu$ is an isomorphism onto an open subset of $\Pp$.
Since $F$ is ample, any positive-dimensional component of the non-klt locus intersects $F$, and Nadel vanishing on $\Pp$ excludes isolated non-klt points outside $F$ (Corollary~\ref{cor:nadel} and Lemma~\ref{lem:Theta}).

For the threefold, the bounds on $C$ are proved only away from the curves $C_v,C_w\subset C$ over the points $P_v,P_w\in S$, whose orbifold indices are $5$ and $7$.
Near the corresponding curves $F_v,F_w\subset F$, we restrict to the surface $(u=0)\cap X$ (Proposition~\ref{prop:lc-F-3.2}) and degenerate $X$ to a toric hypersurface (Proposition~\ref{prop:lc-F-3.3}).
Hence $\alpha(X)=\alpha_p(X)$.

For $n\geq 3$, we have $S_X(E)=\frac{n}{n+1}T_X(E)$, so $\delta_p(X)=\frac{n+1}{n}\alpha(X)$, and the inequality $\delta(X)\geq\frac{n+1}{n}\alpha(X)$ in \eqref{eq:alpha-delta} determines $\delta(X)$.

\subsection*{Structure of the paper}
In Section~\ref{sec:prelim}, we recall weighted projective spaces, orbifold covers, and the valuative descriptions of the alpha and delta invariants, and we prove a criterion for the exceptional divisor of a plt blow-up to compute the local alpha and delta invariants. In Section~\ref{sec:higher}, we construct the examples of dimension $n\geq 4$. The general results of Section~\ref{sec:higher} are also used in Sections~\ref{sec:surface} and~\ref{sec:threefold}. In Sections~\ref{sec:surface} and~\ref{sec:threefold}, we construct the examples of dimension $2$ and $3$, respectively.

\subsection*{Acknowledgements}
The work was partially supported by the National Key R\&D Program of China \#\allowbreak 2024YFA1014400. Jihao Liu would like to thank Bin Dong, Guoxiong Gao, Zeming Sun, Bin Wu, and Leheng Chen for AI assistance. Jihao Liu would like to thank Ruochuan Liu and Gang Tian for consistent support and encouragement. Xian Wu would like to express sincere gratitude to Zhixian Zhu for invaluable guidance and helpful discussions.

\section{Preliminaries}\label{sec:prelim}

A \emph{$\Qq$-Fano variety} is a projective klt variety $X$ such that $-K_X$ is an ample $\Qq$-Cartier divisor.
Let $H_Y$ denote a divisor in $|\Oo_Y(1)|$ for each variety $Y$.
Let $\pi$ be a finite cover, and write the pullback as $\widetilde{D}=\pi^*D$.

\begin{defn}[{\cite[Definition~6.3]{IF00}}]
A weighted hypersurface $X=(f=0)\subset \Pp(a_0,\dots,a_N)$ is called \emph{quasi-smooth} if its affine cone $\widehat{X}=(f=0)\subset \bA^{N+1}$ is smooth away from the origin.
\end{defn}

\begin{defn}[{\cite[Definitions~5.11 and~6.9]{IF00}}]
A weighted projective space $\Pp=\Pp(a_0,\dots,a_N)$ is called \emph{well-formed} if
\begin{equation}\label{eq:w-f-1}
\gcd(a_0,\cdots,\widehat{a_i},\cdots,a_N)=1\quad \text{for any}\  i.
\end{equation}
Moreover, a variety $X\subset \Pp(a_0,\dots,a_N)$ is called \emph{well-formed} if $\Pp(a_0,\cdots,a_N)$ is well-formed and $\operatorname{Sing}(\Pp(a_0,\dots,a_N))\cap X$ has codimension $\geq 2$ in $X$.
In particular, by \cite[6.10]{IF00}, a hypersurface $X=(f=0)\subset \Pp$ is well-formed if
\begin{equation}\label{eq:w-f-2}
\gcd(a_0,\cdots,\widehat{a_i},\cdots,\widehat{a_j},\cdots,a_N)=1\quad \text{for any}\  i\neq j.
\end{equation}
\end{defn}

\begin{defn}
For a well-formed $\Pp(a_0,\dots,a_N)$, the standard affine subset is $U_i=\{x_i\neq 0\}\cong \bA^N/\mu_{a_i}$, where the faithful group action is
$$
\mu_{a_i} \ni \zeta:(x_0,\cdots,\widehat{x_i},\cdots ,x_N) \rightarrow (\zeta^{a_0}x_0,\widehat{x_i},\cdots ,\zeta^{a_N}x_N).
$$
Let $X\subset \Pp(a_0,\dots,a_N)$ be a well-formed subvariety.
Let $\widetilde{X_i}\subset\bA^N$ be the preimage of $X\cap U_i$.
The quotient map $\pi_i:\widetilde{X_i}\to X_i:=X\cap U_i$ is called the \emph{$i$-th orbifold cover} of $X$.

For any point $q\in\Pp$ and any $U_i\ni q$ with preimage $\widetilde{q}$, the stabilizer subgroup of $\widetilde{q}$ in $\mu_{a_i}$ is cyclic of order
$\rho_q:=\gcd\{a_j\mid x_j(q)\neq 0\}$,
called the \emph{orbifold index} of $q$.
In particular, the fibre $\pi_i^{-1}(q)$ consists of $a_i/\rho_q$ points.
\end{defn}

\begin{lem}
If $X$ is well-formed in $\Pp$, then the different $\Diff_X(0):=(K_\Pp+X)|_X-K_X=0$.
Moreover, any orbifold cover $\pi$ is quasi-\'etale, i.e., $\pi^*K_{X_i}=K_{\widetilde{X_i}}$.
\end{lem}

Let $(X,\Delta)$ be a projective klt pair, and let $\operatorname{Val}_X^*$ denote the space of non-trivial valuations on $K(X)$ trivial on $\mathbb{C}^*$, with log discrepancy $A_{X,\Delta}(v)$ and center $\Center_X(v)\subseteq X$.
Fix a big $\Qq$-Cartier Weil divisor $L$ on $X$, and let
$$
R=\bigoplus_{m\geq 0}R_m=\bigoplus_{m\geq 0} H^0(X,\Oo_X(mL)).
$$
Each $v\in\operatorname{Val}_X^*$ induces a filtration $F^\lambda R_m=\{s\in R_m\mid v(s)\geq\lambda\}$ for $\lambda\in\Rr_{\geq 0}$.

\begin{defn}[{cf.~\cite[Section~3]{BJ20}}]
For $v\in\operatorname{Val}_X^*$, we define $N_m:=\dim_\mathbb{C} R_m$ and
\begin{equation}\label{eq:ST}
T_L(v):=\lim_{m\to\infty} \frac{1}{m}\sup \{v(s)\mid s\in R_m \},\qquad
S_L(v):=\lim_{m\to\infty}\frac{1}{mN_m}\max_{\{s_i\}}\sum_{i=1}^{N_m}v(s_i),
\end{equation}
where $\{s_1,\ldots,s_{N_m}\}$ is a basis of $R_m$.
For any ample $\Qq$-Cartier divisor $L'\sim_\Qq \imath L$ with $\imath \in\Qq_{>0}$ and any $c>0$, we have
$$
T_{L'}(cv)=(c\,\imath)\, T_L(v),\qquad S_{L'}(cv)=(c\, \imath)\, S_L(v).
$$

Let $E$ be a prime divisor over $X$, i.e., there exists a birational proper morphism $\mu\colon Y\to X$ such that $E$ is a prime divisor on $Y$.
When $v=v_E:=\mult_E$, we write $T_L(E):=T_L(v_E)$ and $S_L(E):=S_L(v_E)$.
By \cite[Corollary~3.9]{BJ20}, we have
\begin{align*}
T_L(E)&=\sup\big\{x\geq 0\mid \vol(\mu^*L-xE)>0\big\},\\
S_L(E)&=\frac{1}{\vol(L)}\int_0^\infty\vol(\mu^*L-xE)\,dx.
\end{align*}
\end{defn}

\begin{thm}[{cf.~\cite[Theorem~C]{BJ20}}]\label{thm:BJ}
Let $(X,\Delta)$ be a projective klt pair with a big $\Qq$-Cartier divisor $L$.
Define the stability threshold
$$
\delta(X,\Delta;L):=\inf_{E/X}\frac{A_{X,\Delta}(E)}{S_L(E)}.
$$
Then
\begin{align*}
\alpha(X,\Delta;L)&=\inf_{v}\frac{A_{X,\Delta}(v)}{T_L(v)}=\inf_{E/X}\frac{A_{X,\Delta}(E)}{T_L(E)},\\
\delta(X,\Delta;L)&=\inf_{v}\frac{A_{X,\Delta}(v)}{S_L(v)}=\inf_{E/X}\frac{A_{X,\Delta}(E)}{S_L(E)}.
\end{align*}

When $L=-(K_X+\Delta)$, we omit $L$, and we omit $\Delta$ when $\Delta=0$.
\end{thm}

Let $X$ be a projective variety of dimension $n$.
When $L$ is ample, by \cite[Proposition~2.1]{Fuj19b} and \cite[Proposition~3.11]{BJ20}, we have
$$
\frac{1}{n+1}T_L(E)\leq S_L(E)\leq \frac{n}{n+1}T_L(E)
$$
for any prime divisor $E$ over $X$.
In particular,
\begin{equation}\label{eq:alpha-delta}
\frac{n+1}{n}\,\alpha(X)\leq \delta(X)\leq (n+1)\,\alpha(X).
\end{equation}

\begin{rem}
$\lct$, $\alpha$, and $\delta$ admit local versions at a point $p$:
$$
\lct(X\ni p;D)=\sup\left\{c>0 \mid (X,cD)\text{ is lc near }p\right\}.
$$
We restrict to valuations $v$ with $p\in \Center_X(v)$. Then
\begin{align*}
\alpha_p(X)
&=\inf_{E/X,\, p\in \Center_X(E)} \frac{A_X(E)}{T_X(E)}
=\inf_{p\in \Center_X(v)} \frac{A_X(v)}{T_X(v)}
=\inf_{0\le D\sim_{\Qq}-K_X} \lct(X\ni p;D),\\
\delta_p(X)
&=\inf_{E/X,\, p\in \Center_X(E)} \frac{A_X(E)}{S_X(E)}
=\inf_{p\in \Center_X(v)} \frac{A_X(v)}{S_X(v)}.
\end{align*}
The global and local formulas are related by
$$
\alpha(X)=\inf_{p\in X}\alpha_p(X),\quad
\delta(X)=\inf_{p\in X}\delta_p(X).
$$
\end{rem}

\begin{thm}[{\cite[Corollary~1.5]{Fuj19c}, \cite[Theorem~3.7]{Li17}, \cite[Theorem~2.9]{LXZ22}}]\label{thm:FL-criterion}
Let $X$ be a $\Qq$-Fano variety. Then $X$ is uniformly K-stable (resp. K-semistable) if and only if $\delta(X)>1$ (resp. $\delta(X)\geq 1$).
Therefore, $X$ is K-unstable provided that $A_X(E)<S_X(E)$ for some prime divisor $E$ over $X$.
\end{thm}

\begin{lem}
Let $\Pp=\Pp(a_0,\cdots,a_N)$ be a weighted projective space with $\gcd(a_0,\cdots,a_N)=1$, and let $H\in |\Oo_\Pp(1)|$. Then
$$
H^N=\frac{1}{a_0\cdots a_N}.
$$
\end{lem}

\begin{lem}\label{lem:finite-cover}
Let a finite surjective morphism $\pi:(Y',\Delta_{Y'})\to (Y,\Delta_Y)$ be crepant, i.e., $K_{Y'}+\Delta_{Y'}=\pi^*(K_Y+\Delta_Y)$.
Then $(Y',\Delta_{Y'})$ is lc (resp., klt) if and only if $(Y,\Delta_Y)$ is lc (resp., klt).
Moreover, $\lct(Y',\Delta_{Y'};\pi^*D)=\lct(Y,\Delta_Y;D)$.

In particular, let $F$ be a prime divisor over $Y$, and let $F'$ be a prime divisor over $Y'$ whose valuation restricts to a positive multiple of that of $F$ on $K(Y)$.
Let $e$ be the ramification index along $F'$. Then
$$
\mult_{F'}(\widetilde{D})=e\, \mult_F(D),\ A_{Y',\Delta_{Y'}}(F')=e\, A_{Y,\Delta_Y}(F).
$$
\end{lem}

\begin{lem}\label{lem:mult}
Let $(X\ni q)$ be a smooth germ and $D\geq 0$ a $\Qq$-divisor on $X$. Then
$$
\lct(X\ni q;D)\geq\frac{1}{\mult_q D},
$$
with the convention $\frac{1}{0}=+\infty$ (see \cite[Lemma~8.10(1)]{Kol97}).
\end{lem}

\begin{lem}
Let $D$ be a $\Qq$-Cartier $\Qq$-divisor, $\Gamma$ an irreducible curve, and $q$ a closed point on a well-formed $X$ such that $q \in \Gamma\nsubseteq \Supp D$.
Then the local intersection number at $q$ is
\begin{equation}\label{eq:local-mult}
(\widetilde{D}\cdot \widetilde{\Gamma})_{\widetilde{q}}
=\rho_q(D\cdot \Gamma)_{q}.
\end{equation}
\end{lem}
\begin{proof}
Choose $i$ such that $q\in X_i$.
By the projection formula, we have
$$
\frac{a_i}{\rho_q}(\widetilde{D}\cdot \widetilde{\Gamma})_{\widetilde{q}}
=\sum_{q'\in \pi_i^{-1}(q)}(\pi^*D\cdot \widetilde{\Gamma})_{q'}=(D\cdot (\pi_*)\widetilde{\Gamma})_q=a_i(D\cdot \Gamma)_q.
$$
Hence \eqref{eq:local-mult} holds.
Since the right-hand side of \eqref{eq:local-mult} does not involve $i$, the left-hand side does not depend on the choice of $i$.
\end{proof}

\begin{prop}\label{prop:local}
Let $X$ be a $\Qq$-Fano variety, and let $p\in X$ be a closed point.
Assume that $\sigma:(Y,E)\to(X,p)$ is a projective birational morphism of
normal varieties whose exceptional locus is a single prime divisor $E$, with $\sigma^{-1}(p)=E$.
Suppose that $(Y,E)$ is plt and $-E$ is $\sigma$-ample.
Assume that
$$
\alpha(E,\Diff_E(0))\geq 1.
$$
Then $E$ computes the local alpha and delta invariants at $p$:
$$
\alpha_p(X)=\frac{A_X(E)}{T_X(E)},\quad \delta_p(X)=\frac{A_X(E)}{S_X(E)}.
$$
\end{prop}
\begin{proof}
For any $\Qq$-divisor $D\geq 0$ with $D\sim_{\Qq} -K_X$ and $p\in\Supp D$, let $a:=A_X(E)$ and $d:=\mult_E(D)>0$.
Let $\widetilde{D}:=\sigma^{-1}_*D$ and $\Delta_E:=\Diff_E(0)$.
The restriction to $E$ of a pullback from $X$ is $\Qq$-linearly trivial. Therefore, by the adjunction formula, we have
\begin{gather*}
K_E+\Delta_E=(\sigma^*K_X+aE)|_E \sim_{\Qq} a E|_E,\\
\widetilde{D}|_E=(\sigma^*D-d E)|_E \sim_{\Qq} -d E|_E.
\end{gather*}
Let $S:=\frac{a}{d}\widetilde{D}|_E$. Then $S\sim_{\Qq} -(K_E+\Delta_E)$.
It follows that $(E,\Delta_E+S)$ is lc since $\alpha(E,\Delta_E)\geq1$.
Choose any $0\leq c<a/d$, and let $t=\frac{cd}{a}<1$.
Since $(Y,E)$ is plt, $(E,\Delta_E)$ is klt.
Together with $(E,\Delta_E+S)$ being lc, it follows that $(E,\Delta_E+c(\widetilde{D}|_E))=(E,\Delta_E+tS)$ is klt when $0\leq t<1$.
Thus $(Y,E+c\widetilde{D})$ is plt near $E$ by inversion of adjunction \cite[Theorem~4.9(1)]{Kol13}.
Therefore,
$$
K_Y+E+c\widetilde{D}=\sigma^*(K_X+cD)+(a-cd)E
$$
implies that $(X,cD)$ is klt near $p$.
Moreover, $\lct(X\ni p;D)\geq a/d$, hence $\alpha_p(X)=A_X(E)/T_X(E)$.

Write $D=\frac{1}{m}\operatorname{div}(s)$ for some $m>0$ and $s\in R_m:=H^0(X,\Oo_X(-mK_X))$.
If $v_E(s)=0$, then $p\notin\Supp(D)$, so $\Center_X(v)\not\subset\Supp(D)$ and $v(s)=0$.
If $v_E(s)>0$, then $(X,\frac{a}{v_E(D)}D)$ is lc near $p$, so
$$
0\leq A_{(X,\frac{a}{v_E(D)}D)}(v)=A_X(v)-\frac{a}{v_E(D)}v(D).
$$
In both cases, for any $0\neq s\in R_m$, we have
$v(s)\leq \frac{A_X(v)}{A_X(E)}\,v_E(s)$.
By \eqref{eq:ST}, we obtain
$$
S_X(v)\leq\frac{A_X(v)}{A_X(E)}\,S_X(E).
$$
Taking the infimum over all $v$ with $p\in \Center_X(v)$, we obtain $\delta_p(X)=A_X(E)/S_X(E)$.
\end{proof}

\begin{lem}[{\cite[Lemma~3.1]{ST24}}]\label{lem:nadel-ST}
Let $(X,\Delta)$ be a projective pair with $\Delta\geq 0$ and $D$ a $\Qq$-Cartier Weil divisor on $X$ such that $D-K_X-\Delta$ is nef and big.
Let $\mathcal{J}=\mathcal{J}((X, \Delta);-D)$ be the multiplier ideal sheaf associated with $-D$ with respect to $(X,\Delta)$.
\begin{enumerate}[(i)]
\item There exists an inclusion $\mathcal{J}\hookrightarrow \Oo_X(D)$.
\item $H^i(X,\mathcal{J})=0$ for any $i>0$.
\item If $D$ is Cartier at a point $x\in X$, then
$$
\mathcal{J}_x =\mathcal{J}((X,\Delta);0)_x\otimes \Oo_X(D)_x.
$$
\end{enumerate}
\end{lem}
\begin{rem}
In \cite[Lemma~3.1]{ST24}, the pair $(X,\Delta)$ is assumed to be lc. The proof there does not use the log canonicity of $(X,\Delta)$, so we omit the assumption.
\end{rem}

\begin{prop}
Let $(X,\Delta)$ be a projective pair with $\Delta\geq 0$.
Let $H$ be a big and nef $\Qq$-Cartier Weil divisor.
Assume that there exist $\kappa, d>0$ and $r\in\ZZ_{>0}$ such that $-K_X\sim_\Qq \kappa H$, $\Delta \sim_\Qq dH$, and $rH$ is Cartier at a closed point $x\in X$.
If $\kappa-r-d>0$, then $x$ is not an isolated point in $\Nklt(X,\Delta)$.
\end{prop}
\begin{proof}
Let $\mathcal{J}:=\mathcal{J}((X,\Delta);rH)$. There exists an exact sequence
$$
0\to\mathcal{J} \to \Oo_X(-rH)\to \mathcal{Q}:=\Oo_X(-rH)/\mathcal{J}\to 0,
$$
which induces an exact sequence
$$
H^0(X,\Oo_X(-rH))\to H^0(X,\mathcal{Q})\to H^1(X,\mathcal{J})
$$
where $H^0(X,\Oo_X(-rH))=0$ and $H^1(X,\mathcal{J})=0$ by Lemma~\ref{lem:nadel-ST}(ii), hence $H^0(X,\mathcal{Q})=0$.

Suppose that $x$ is an isolated point of $\Nklt(X,\Delta)$. Then $x\in \Supp\left(\Oo_X/\mathcal{J}((X,\Delta);0)\right)$, since $(X,\Delta)$ is not klt at $x$.
By Lemma~\ref{lem:nadel-ST}(iii), we have
\begin{align*}
\mathcal{Q}_x &\cong\left( \Oo_X(-rH)/\mathcal{J}\right)_x
\cong \Oo_X(-rH)_x/\left( \mathcal{J}((X,\Delta);0)_x\otimes \Oo_X(-rH)_x\right) \\
&\cong \Oo_{X,x}/\mathcal{J}((X,\Delta);0)_x.
\end{align*}
Thus $x$ is an isolated point of $\Supp(\mathcal{Q})$, hence $H^0(X,\mathcal{Q})\neq 0$ by gluing local sections, a contradiction.
\end{proof}

Since $rH_X$ is Cartier at $x$ if and only if $\rho_x\mid r$, we obtain the following corollary.

\begin{cor}\label{cor:nadel}
Let $X=\Pp(a_0,\cdots, a_N)$ be a well-formed weighted projective space.
Let $\kappa, d>0$, and let $\Delta\geq 0$ be a $\Qq$-divisor on $X$ such that $-K_X\sim_\Qq \kappa H_X$ and $\Delta \sim_\Qq dH_X$.
Let $x\in X$ be a closed point with orbifold index $\rho\in\ZZ_{>0}$.
If $\kappa-\rho-d>0$, then $x$ is not an isolated point in $\Nklt(X,\Delta)$.
\end{cor}

\section{Higher dimensional examples}\label{sec:higher}

Fix $n \geq 4$, and set $r=n-3$, $M=2n-1$, $R=2M=4n-2$, and $Q=R+4=4n+2$.
Let $X$ be the degree-$Q$ hypersurface
$$
X=(xf_R=y^Q-h_Q)\subset \Pp(4,1,2^r,4,M,1)_{x,u,z_1,\cdots,z_r,v,w,y}
$$
of dimension $n$, where
$$
f= w^2+u^R+\sum_{i=1}^{r}z_i^M+v^{n-1}z_1,
$$
and $h=h_Q(u,z,v,w,y)$ is a polynomial of degree $Q$ which satisfies $\coeff_{y^Q}(h)= 0$ and
\begin{equation}\label{eq:assumption}
\coeff_{v^nz_2}(h)\neq 0\ \text{for}\ n\geq 5,\quad
\coeff_{u^2v^4}(h)\neq 0\ \text{for}\ n=4.
\end{equation}
Then $-K_X\sim_\Qq H_X$ is ample.
For convenience, we write $G=y^Q-h$, $W=\Pp(1,2^r,4,M)$, and $S=(f=0)\subset W$.

\begin{lem}
$S$ is quasi-smooth, integral, and well-formed in $W$.
\end{lem}
\begin{proof}
The partial derivatives of $f$ are
\begin{gather*}
f_u=2Mu^{2M-1},\quad f_{z_1}=Mz_1^{M-1}+v^{n-1},\quad f_{z_j}=Mz_j^{M-1}\ (2\le j\le r),\\
f_v=(n-1)v^{n-2}z_1,\quad\text{and}\quad f_w=2w.
\end{gather*}
The only critical point is the origin. Thus $S$ is quasi-smooth in $W$.
Since $f=w^2+\left( u^R+\sum_{i=1}^{r}z_i^M+v^{n-1}z_1\right) $ is irreducible in $\mathbb{C}(u,z_2,\ldots,z_r,v)(z_1)[w]$, $S$ is integral by Gauss's lemma.

The locus of points on $S$ with non-trivial stabilizer in $W$ is contained in $\{u=w=0\}\cap S$, which has codimension $2$.
Hence $S$ is well-formed in $W$.
\end{proof}

\begin{prop}\label{prop:alpha-S}
$\alpha(S;H_S)=1$.
\end{prop}
\begin{proof}
Let $U:=(u=0)\cap S\sim_{\Qq} H_S$. As for $S$, $U$ is integral and quasi-smooth in $W$.

For any $\Qq$-divisor $D\geq 0$ on $S$ with $D\sim_\Qq H_S$, write
$$
D=\gamma U+(1-\gamma)D_0,\quad 0\leq \gamma\leq 1.
$$
By convexity of lc boundaries, it is enough to consider the case $U \nsubseteq\Supp D$.

For any point $q\in S$, it suffices to find an integral curve $\Gamma$ through $q$ which is not contained in $\Supp D$, is smooth at $q$, and satisfies $\rho \, (H_S\cdot \Gamma)\leq 1$, where $\rho$ is the orbifold index of $q$.
By \eqref{eq:local-mult}, we have
$$
\mult_{\widetilde{q}}\widetilde{D}\leq (\widetilde{D}\cdot \widetilde{\Gamma})_{\widetilde{q}}=\rho\,(D\cdot \Gamma)_q\leq \rho\,(H_S\cdot \Gamma) \leq 1.
$$
Hence $\lct(S\ni q;D)=\lct(\widetilde{S}\ni\widetilde{q};\widetilde{D})\geq 1$ by Lemmas~\ref{lem:finite-cover} and~\ref{lem:mult}.
We construct $\Gamma$ case by case.

\medskip \noindent
\textbf{Case 1.} $u(q)\neq 0$.
On the affine chart $\{u=1\}$, write $q=[1,\mathbf{a_i},b,c]$.
Consider the closed embedding $\iota:\Pp(1,2,M)_{t,s,\omega}\hookrightarrow W$ defined by
$$
u=t,\ z_i=a_it^2+h_is,\ v=bt^4+Ast^2+Bs^2,\ w=\omega,
$$
where $h_1\neq 0$.
Let $\Gamma:=\operatorname{Im}(\iota)\cap S$. Then $q\in \Gamma$, since $\iota([1,0,c])=q$.
We choose $\mathbf{h}$, $A$, and $B$ below so that the following three claims hold.

\indent \emph{$\Gamma$ is integral.}
Assume that
$$
L(\mathbf{h},B)=\sum h_i^M+B^{n-1}h_1\not\equiv 0.
$$
When $t=0$, $\Gamma=\omega^2+L(\mathbf{h},B)s^M\not\equiv 0$.
When $t=1$, let
$$
P_B(s):=1+\sum (a_i+h_is)^M+(b+As+Bs^2)^{n-1}(a_1+h_1s),
$$
a polynomial in $s$ of odd degree $M$.
Therefore, $\omega^2+P_B(s)$ is irreducible in $\mathbb{C}(s)[\omega]$, so $\Gamma$ is integral.

\indent \emph{$\Gamma$ is smooth at $q$.}
Since $P_B'(0)=\langle f_{\mathbf{z}}(q),\mathbf{h}\rangle+Af_v(q)$,
$\Gamma$ is smooth at $q$ if and only if $c\neq 0$ or
\begin{equation}\label{eq:choose-Ah}
\langle f_{\mathbf{z}}(q),\mathbf{h}\rangle+Af_v(q)\neq 0.
\end{equation}
If $c=0$, the case $f_{\mathbf{z}}(q)=f_v(q)=0$ cannot occur:
applying Euler's formula to $f_R$, we get $Rf=uf_u+2\sum z_i f_{z_i}+4vf_v+Mwf_w$.
Then $f_{\mathbf{z}}(q)=0$ implies $2bf_v(q)+M=0$.

\indent
\emph{$\Gamma \nsubseteq \Supp D$.}
Let $q'=[1,\mathbf{a_i'},b',c']\in S\setminus \Supp D$. With the choice below, $q'\in\Gamma$, since $\iota([1,1,c'])=q'$.
Set
$$
\mathbf{h}:=\mathbf{a'}-\mathbf{a},\ A=b'-b-B.
$$
Since $h_1\neq 0$, the polynomial $L(\mathbf{h},B)$ in $B$ has finitely many zeros.
If $f_v(q)\neq 0$, the polynomial in $B$
$$
-f_v(q)B+\langle f_{\mathbf{z}}(q),\mathbf{h}\rangle+f_v(q)(b'-b)=\langle f_{\mathbf{z}}(q),\mathbf{h}\rangle+Af_v(q)
$$
has at most one zero.

When we take (i) general $B$, (ii) $a_1'\neq a_1$, and (iii) $f_{\mathbf{z}}(q)(\mathbf{a'}-\mathbf{a})\neq 0$ whenever $f_v(q)=0$, the three claims hold.
Conditions (i), (ii), and (iii) are non-empty open conditions, so a curve $\Gamma$ with the three properties exists.
Now $\rho=1$, and
$$
(H_S\cdot \Gamma)=2M\cdot H_{\Pp(1,2,M)}^2=1.
$$

\medskip
\noindent
\textbf{Case 2.a.} $u(q)=0$, $z(q)\neq 0$, and $n\geq 5$. Write $q=[0,\mathbf{a_i},b,c]$.
Consider the closed embedding $\iota:\Pp(2,2,M)_{t,s,\omega}\hookrightarrow W$ defined by
$$
u=0,\ z_i=a_it+h_is,\ v=bt^2+Ast+Bs^2,\ w=\omega,
$$
where $\mathbf{a}$ and $\mathbf{h}$ are linearly independent.
Let $\Gamma:=\operatorname{Im}(\iota)\cap S$. Then $q\in \Gamma$, since $\iota([1,0,c])=q$.
As in Case 1, a curve $\Gamma$ with the three properties exists provided that there exists $q'=[0,\mathbf{a'},b',c']\in S\setminus \Supp D$ with (i) $\mathbf{a'} \notin \mathbb{C} \mathbf{a}$, (ii) $a_1'\neq a_1$, and (iii) $f_z(q)(\mathbf{a'}-\mathbf{a})\neq 0$ whenever $f_v(q)=0$.
Now $\rho\leq 2$, and
$$
(H_S\cdot \Gamma)\leq 2M\cdot H_{\Pp(2,2,M)}^2=\frac{1}{2}.
$$

\medskip
\noindent
\textbf{Case 2.b.} $u(q)=0$, $z(q)\neq 0$, and $n=4$.
Set $\Gamma=U$.
Now $\rho\leq 2$, and
$(H_S\cdot \Gamma)=H_S^2=\frac{1}{4}$.

\medskip
\noindent
\textbf{Case 3.} $u(q)=z(q)= 0$. Then $q=P_v$.
Consider the closed embedding $\iota:\Pp(4,2,M)_{t,s,\omega}\hookrightarrow W$ defined by
$$
u=0,\ z_i=h_is,\ v=t,\ w=\omega.
$$
Let $\Gamma:=\operatorname{Im}(\iota)\cap S$. Then $P_v\in \Gamma$, since $\iota([1:0:0])=P_v$.
As in Case 1, a curve $\Gamma$ with the three properties exists provided that there exists $q'\in S\setminus \Supp D$ with (i) $u(q')=0$ and (ii) $z_1(q')v(q')\neq 0$.
Now $\rho=4$, and
$$
(H_S\cdot \Gamma)=2M \cdot H_{\Pp(4,2,M)}^2=\frac{1}{4}.
$$
Hence $\alpha(S;H_S)\geq 1$, and $D=U$ shows that $\alpha(S;H_S)\leq 1$.
\end{proof}

\begin{cor}\label{cor:alpha-W}
Let $\Delta:=\left(1-\frac{1}{Q}\right)S$. Then
$\alpha(W,\Delta) = 1$.
\end{cor}
\begin{proof}
We have $-K_W-\Delta\sim_\Qq \theta H_W$, where $\theta=R/Q$.
To obtain the lower bound, it suffices to show that $(W,\Delta+\theta D)$ is lc for any $\Qq$-divisor $D\geq 0$ with $D\sim_\Qq H_W$.
Write
$$
D=\frac{\gamma}{R}S+(1-\gamma)D_0,\quad 0\leq \gamma \leq 1.
$$
When $\gamma=1$, $(W,\Delta+\theta D)=(W,S)$ is lc since $S$ is quasi-smooth in $W$.
By convexity of lc boundaries, it is enough to consider the case $S\nsubseteq \Supp(D)$.

By Proposition~\ref{prop:alpha-S}, $(S, D|_S)$ is lc.
Moreover, $(W,S+D)$ is lc near $S$ by inversion of adjunction \cite[Theorem]{Kaw07}.
On the open subset $W\setminus S$, $(W,S+D)=(W,D)$.
Since $W$ is toric, by \cite[Theorem~F]{BJ20}, $\alpha(W;H_W)$ is computed by one of the torus-invariant $\Qq$-divisors $\frac{1}{a_j}(x_j=0)\sim_\Qq H_W$, where $W=\Pp(a_0,\dots,a_N)_{x_0,\dots,x_N}$. Hence $\alpha(W;H_W)=\min_ja_j=1$, so $(W,S+D)$ is lc globally.
Write
$$
\Delta+\theta D=\left(1-\frac{1}{Q}\right) \left(S+\frac{R-1}{Q-1} D\right)+\frac{1}{Q}D.
$$
Therefore, $(W,\Delta+\theta D)$ is lc.
Conversely, $D=\frac{1}{R}S$ shows that $\alpha(W,\Delta)\leq 1$.
\end{proof}

Let
$$
X=(xf=y^g-h_Q)\subset \Pp(a,c_1,\cdots,c_n,b)_{x,z_1,\cdots,z_n,y}
$$
be a weighted hypersurface, where $f(\mathbf{z})$ is an irreducible homogeneous polynomial of degree $R$, $h(\mathbf{z},y)$ is a homogeneous polynomial of degree $Q=R+a=bg$, $\coeff_{y^g}(h_Q)=0$, and $S=(f=0)$ is quasi-smooth in the well-formed weighted projective space $W= \Pp(c_1,\cdots,c_n)$.

\begin{prop}\label{prop:plt-3,4}
There exists a primitive weighted blow-up $\sigma:Y\to X$ at $p=P_x=[1,0,\cdots,0]$ with weight
\begin{equation}\label{eq:wt-4}
\mathbf{w}=\frac{1}{d}\left(0,gc_1,\cdots,gc_n,R\right)
\end{equation}
on the local chart $\{x=1\}$ over $\mu_a$, where $d=\gcd(gc_1,\cdots,gc_n,R)=\gcd(g,a)$.
Let $E\subset Y$ and $E'\subset\widetilde{Y}$ denote the exceptional prime divisors, where $\widetilde{\sigma}:\widetilde{Y}\to\widetilde{X}$ is the weighted blow-up on the local cover $\pi:\widetilde{X}\to X$ over $\mu_a$.
We have the commutative diagram
$$
\begin{tikzcd}
(E'\subset\widetilde{Y}) \arrow[d, "\widetilde\sigma"'] \arrow[r, "q"] & (E\subset Y) \arrow[d, "\sigma"] \\
(\widetilde{p}\in\widetilde{X}) \arrow[r, "\pi"']                                    & (p\in X)
\end{tikzcd}
$$
Then the following hold.
\begin{enumerate}[(i)]
\item The exceptional divisor on the cover is
$$
E'=(f-y^g=0)\subset \Pp\left(\frac{1}{d} \left( gc_1,\cdots,gc_n,R\right) \right).
$$
\item The quotient map $q$ has degree $a$, and $q^*E=\frac{a}{d}E'$.
\item We have
$$
(E,\Diff_E(0))\cong \left( W,\left(1-\frac{1}{g} \right)S\right).
$$
\end{enumerate}
\end{prop}
\begin{proof}
On the local cover $\{x=1\}$ over $\mu_a$, take the weighted blow-up of the origin with weights
$$
\mathbf{w}=\frac{1}{d}\left(gc_1,\cdots,gc_n,R\right).
$$
We have
$$
\operatorname{wt}_{\mathbf{w}}(f)=\operatorname{wt}_{\mathbf{w}}(y^g)<\operatorname{wt}_{\mathbf{w}}(h_Q),
$$
where the inequality follows from $\coeff_{y^g}(h_Q)=0$.
Hence the exceptional divisor on the cover is
$$
E'=(y^g-f=0)\subset \Pp\left(\frac{1}{d} \left( gc_1,\cdots,gc_n,R\right) \right),
$$
which is integral.
Passing to the quotient by $\mu_a$, we have
$$
E\cong E'/\mu_a\cong \Pp(c_1,\ldots,c_n)=W.
$$
To see this, for any $\lambda\in\mu_{ag}$, set $\eta:=\lambda^{-a}\in\mu_g$. Then the element $\lambda^{-g}\in\mu_a$ acts on $E'$ (after rescaling by $\lambda^d$) via
$$
\mu_a\ni\lambda^{-g}\colon [z_i, y]\longrightarrow [\lambda^{-gc_i}z_i, \lambda^{-gb}y]=[z_i, \lambda^{R-gb}y]=[z_i, \eta y].
$$
Since $\gcd(g/d,R/d)=1$, rescaling by $s\in\mu_{g/d}$ yields
$$
[s^{\frac{g}{d}c_i}z_i, s^{\frac{R}{d}}y]=[z_i, s^{\frac{R}{d}}y],
$$
which already absorbs the subgroup $\mu_{g/d}\subset\mu_g$.
Thus the $\mu_a$-action on $E'$ factors through $\mu_g/\mu_{g/d}\cong\mu_d$.
Taking invariants $y^g=f(z)$ yields $E\cong E'/\mu_a \cong W$.
Hence $q|_{E'}\colon E'\to E$ is the degree-$d$ cover given by forgetting $y$, which is totally ramified along $S$ and quasi-\'etale over $W\setminus S$.
Therefore $q^*E=\frac{a}{d}E'$, since
$$
a=\deg(q)=e(E'/E)\cdot [\mathbb{C}(E'):\mathbb{C}(E)]=e(E'/E)\cdot d.
$$

Near $E'$, the variety $Y$ is locally given as the quotient of
$$
V:=\big(f(\mathbf{z})-y^g+t^{a/d}\widetilde{h}=0\big)\subset\bA^1_t\times\big(\bA^{n+1}_{\mathbf{z},y}\setminus\{0\}\big)
$$
by $\mathbb{C}^*\times\mu_a$, where $(s,\zeta)\in\mathbb{C}^*\times\mu_a$ acts via
$$
(s,\zeta)\cdot (t,z_1,\ldots,z_n,y)
=\big(s^{-1}t,(s^{g/d}\zeta)^{c_1}z_1,\ldots,(s^{g/d}\zeta)^{c_n}z_n,s^{R/d}\zeta^b y\big).
$$
Over a general point of any prime divisor $D\subset E\cong W$, at most one coordinate $z_k$ vanishes.
Since $W$ is well-formed, any stabilizer element $(s,\zeta)$ satisfies $s^{g/d}\zeta=1$.
Hence $\zeta=s^{-g/d}\in\mu_a$ and $s\in\mu_{ag/d}$, and the action on $V$ reduces to
$$
s:(t,z_1,\ldots,z_n,y) \rightarrow \big(s^{-1}t,z_1,\ldots,z_n,s^{-a/d}y\big).
$$
Consider the subgroup $\mu_{a/d}\subset\mu_{ag/d}$, which fixes the divisor $\{t=0\}$ pointwise.
Passing to the quotient by $\mu_{a/d}$ replaces $t$ with the invariant coordinate $t_1:=t^{a/d}$, and the induced action of the quotient group $\mu_{ag/d}/\mu_{a/d}\cong\mu_g$ is given by $\omega:=s^{-a/d}\in\mu_g$ via $\omega\cdot (t_1,y)=(\omega t_1,\omega y)$.
Along $D=S$ (where $y=0$), the $\mu_g$-action fixes $(t_1,y)=(0,0)$ and thus has local index $g$.
Along any prime divisor $D\neq S$ (where $y\neq 0$), the stabilizer at $(0,y)$ is trivial.
Therefore, $\Diff_E(0)=\big(1-\frac{1}{g}\big)S$.

Finally, since $W$ is well-formed and $S$ is quasi-smooth in $W$, the pair $(E,\Diff_E(0))\cong \big(W,(1-\frac{1}{g})S\big)$ is klt.
By inversion of adjunction, $(Y,E)$ is plt near $E$, and $-E$ is $\sigma$-ample.
\end{proof}

Let $H:=H_X\in |\Oo_X(1)|$, and let $R=\bigoplus_{m\geq 0}R_m$ be the section ring, where $R_m:=H^0(X,\Oo_X(m))$.
A valuation $\nu\in \operatorname{Val}_X^*$ induces a bigraded associated graded ring
$$
\operatorname{gr}_F^\bullet R=\bigoplus_{m\geq 0}\bigoplus_{k\geq 0}\operatorname{gr}_F^k R_m,\quad \operatorname{gr}_F^k R_m:=F^k R_m/F^{k+1}R_m.
$$
Let $h_{m,k}:=\dim_\mathbb{C}(\operatorname{gr}_F^k R_m)$. Then the maximum in \eqref{eq:ST} for $v=\nu$ equals $W_m:=\sum_{k\geq 0}k\,h_{m,k}$.
Suppose that there exists a regular sequence $\{H_1,\cdots,H_c\}$ of homogeneous polynomials such that
$$
\operatorname{gr}^\bullet_F R\cong \mathbb C[x_0,\ldots,x_N] \big/ (H_1,\cdots,H_c).
$$
Let $\deg(x_i)=(d_i,w_i)$ be the bidegrees, where $d_i=\deg_H(x_i)$ and $w_i=\nu(x_i)$.
The bigraded Hilbert series is
$$
H(t,s)=\sum_{m\geq 0}\sum_{k\geq 0}h_{m,k}t^ms^k=
\displaystyle\prod_{j=1}^{c}\left( 1-t^{h_j}s^{l_j}\right) \bigg/
\displaystyle\prod_{i=0}^{N}\left( 1-t^{d_i}s^{w_i}\right),
$$
where $h_j=\deg_H(H_j)$ and $l_j=\operatorname{wt}_{\nu}(H_j)$.
Let $C=\sum_i w_i/d_i-\sum_j l_j/h_j$.
A direct calculation shows that, as $m\to +\infty$,
\begin{equation}\label{eq:NW}
N_m=[t^m]\, H(t,1) \sim \frac{H^n}{n!}m^n,\quad
W_m=\left.[t^m]\, \frac{\partial H}{\partial s}\right|_{s=1} \sim \frac{CH^n}{(n+1)!}m^{n+1}.
\end{equation}

For the hypersurfaces $X$ in this paper, $R=\mathbb{C}[x,z_1,\cdots, z_n,y]/(xf-G)$.
Let $\mathbf{w}=(0,w_1,\cdots,w_n,w_{n+1})$ be the weight of the blow-up on the local cover $\{x=1\}$ (for example \eqref{eq:wt-4}).
Since $\mult_{E'}(x,z_1,\cdots,z_n,y)=(0,w_1,\cdots,w_n,w_{n+1})$ and $q^*E=eE'$, we have
$$
\mult_E(x,z_1,\cdots,z_n,y)=\frac{1}{e}(0,w_1,\cdots,w_n,w_{n+1}).
$$
Let $\nu:=e\cdot v_E=\operatorname{wt}_{\mathbf{w}}$, where $v_E=\mult_E$.
Then the associated graded ring induced by $\nu$ is
$$
\operatorname{gr}^\bullet_F R
\cong \frac{\mathbb C[x,z_1,\cdots, z_n,y]}{\operatorname{in}_{\mathbf{w}}(xf-G)},
$$
with bidegree $\deg(\cdot)=(\deg_H(\cdot ),\nu(\cdot))$.
Here, $\operatorname{in}_{\mathbf{w}}(xf-G)$ denotes the lowest-weight term of $xf-G$ with respect to the weight $\mathbf{w}$.

\begin{prop}\label{prop:compute}
Let $(h,l)$ be the bidegree of $\operatorname{in}_{\mathbf{w}}(xf-G)$, that is,
$$
h=\deg_H(\operatorname{in}_{\mathbf{w}}(xf-G))\quad\text{and}\quad l=\operatorname{wt}_{\mathbf{w}}(\operatorname{in}_{\mathbf{w}}(xf-G)).
$$
Then the exceptional divisor $E$ of the weighted blow-up with weight $\mathbf{w}$ satisfies
\begin{equation}\label{eq:ST-3,4}
T_H(E)=\frac{1}{e}\max_i \frac{w_i}{d_i}, \qquad
S_H(E)=\frac{1}{e(n+1)}
\left(
\sum_{i=0}^{N}\frac{w_i}{d_i}-\frac{l}{h}
\right).
\end{equation}
\end{prop}
\begin{proof}
Let $s_0=x_0^{a_0}\cdots x_N^{a_N}\in R_m$ be a non-zero monomial, where $\deg_H(x_i)=d_i$.
Then
$$
\frac{v_E(s_0)}{m}=\frac{1}{e}\frac{\nu(s_0)}{m}=\frac{1}{e}\frac{\sum a_iw_i}{\sum a_id_i}\leq \frac{1}{e}\max_i\frac{w_i}{d_i}.
$$

For any $s\in R_m$, let $k:=\nu(s)$. Then $\operatorname{in}_{\mathbf{w}}(s)\in \operatorname{gr}^k_F R_m$, so there exists a monomial $s_0\in R_m$ with $\nu(s_0)=k$.
Hence $\frac{\nu(s)}{m}=\frac{k}{m}\leq \max_i\frac{w_i}{d_i}$.
Conversely, the $\Qq$-divisors $\frac{1}{d_i}\operatorname{div}(x_i) \sim_\Qq H$ show that $T_H(E)\geq\frac{1}{e}\max_i\frac{w_i}{d_i}$.
By \eqref{eq:ST}, we have
\begin{align*}
S_H(E)=\lim_{m\to \infty} \frac{1}{mN_m}\max_{\{s_i\}}\sum_{i=1}^{N_m}v_E(s_i)&=\frac{1}{e}\lim_{m\to \infty} \frac{1}{mN_m}\max_{\{s_i\}}\sum_{i=1}^{N_m}\nu(s_i)\\
&=\frac{1}{e}\lim_{m\to \infty}\frac{W_m}{mN_m}.
\end{align*}
Therefore, the formula for $S_H(E)$ follows from \eqref{eq:NW}.
\end{proof}

By Proposition~\ref{prop:plt-3,4}, there exists a weighted plt blow-up at $p$ with exceptional divisor $E$ such that $(E,\Diff_E(0))\cong(W,(1-\frac{1}{g})S)$. In our examples, $\alpha(E,\Diff_E(0))\geq 1$ (Corollary~\ref{cor:alpha-W} and Proposition~\ref{prop:alphaW-3}).
For the weight \eqref{eq:wt-4}, the log discrepancy of $E$ and the invariants of $E$ with respect to $H$ are
\begin{equation}\label{eq:ST-1}
A_X(E)=\frac{1}{a}\Big(g\sum_i c_i+(1-g)R\Big),\quad T_H(E)=\frac{Q}{ab},\quad\text{and}\quad S_H(E)=\frac{nQ}{ab(n+1)}.
\end{equation}

For the higher dimensional examples, we have
$$
X\cong \proj \mathbb{C}[x,u,z_1,\cdots,z_r,v,w,y]/(xf-y^Q+h_Q),
$$
so the associated graded ring is
$$
\operatorname{gr}^\bullet_F R \cong \mathbb{C}[x,u,z_1,\cdots,z_r,v,w,y]/(xf-y^Q).
$$
Hence we obtain that
$$
A_X(E)= \frac{R}{4},\quad
T_X(E)=\frac{Q}{4}, \quad\text{and}\quad S_X(E)=\frac{nQ}{4(n+1)}.
$$

From now on, let $\theta:={A_X(E)}/{T_H(E)}=\frac{R}{Q}$, and let $D\geq 0$ be any $\Qq$-divisor on $X$ with $D\sim_\Qq H_X$.
By Propositions~\ref{prop:plt-3,4} and~\ref{prop:local} and Corollary~\ref{cor:alpha-W}, $(X,\theta D)$ is lc at $p$.
Moreover, $X$ is klt at $p$ and
\begin{equation}
\alpha_p(X)=\frac{A_X(E)}{T_X(E)}
=\frac{R}{Q},\quad
\delta_p(X)=\frac{A_X(E)}{S_X(E)}=\frac{(n+1)R}{nQ}<1.
\end{equation}

For convenience, we write $\Pp=\Pp(1,2^r,4,M,1)$, $C=\{f=0\}\subset \Pp$, and $C^\circ=C\setminus \{P_y\}$.
Below, a \emph{local cover} means the standard orbifold cover associated to one of the coordinates $u,z_i,v,w$, and $\widetilde{S}$ and $\widetilde{C}$ denote the corresponding covers of $S$ and $C$.

\begin{lem}\label{lem:C-4}
$C^\circ$ is quasi-smooth and $C$ is well-formed in $\Pp$.
\end{lem}
\begin{proof}
On local covers, $\widetilde{C}=\widetilde{S}\times \bA_y^1$.
Hence $C^\circ$ is quasi-smooth since $S$ is quasi-smooth in $W$.
The gcd of the weights after removing any two is $1$, so $C$ is well-formed in $\Pp$.
\end{proof}

\begin{prop}\label{prop:X}
$X$ is integral, normal, and well-formed.
\end{prop}
\begin{proof}
The polynomials $f$ and $G$ are coprime since $G$ has the term $y^Q$. Hence $xf-G$ is irreducible as a polynomial in $x$, and $X$ is integral by Gauss's lemma.

The gcd of the weights after removing any two is $1$, so $X$ is well-formed in $\Pp(4,1,2^r,4,M,1)$.

On the affine cone $\widehat{X}\subset \bA^{n+2}$, any singular point $q$ satisfies
$$
f(q)=0,\quad G(q)=0,\quad\text{and}\quad x(q)df(q)=dG(q).
$$
We have $\dim Z=n-1$ for $Z:=(f=G=0)\subset \bA^{n+1}$.
If $u,z_i,v,w$ are not all zero at $q$ and $f(q)=0$, then $df(q)\neq 0$ since $S$ is quasi-smooth.
Moreover, $xdf=dG$ has at most one solution $x$ for fixed $(u,\mathbf{z},v,w,y)$.
It follows that any fibre of the projection
$$
\widehat{X}\cap \{t\neq 0\}\longrightarrow Z\cap \{t\neq 0\},\quad \text{where\  $t\in\{u,v,w,z_i,y\}$\ with\ $t(q)\neq 0$},
$$
restricted to the singular locus has at most one point, so
$$
\dim \operatorname{Sing}\left(\widehat{X}\right) \cap\{t \neq 0\} \leq n-1.
$$
If $u,z_i,v,w$ are all zero at $q$,
then
$$
\operatorname{Sing} \left(\widehat{X}\right)\cap \{u=v=w=\mathbf{z}=0\} \subset \{u=v=w=\mathbf{z}=y=0\},
$$
so $\dim\big(\operatorname{Sing}(\widehat{X})\cap\{u=v=w=\mathbf{z}=0\}\big)\leq 1$.
As $\widehat{X}$ is a hypersurface, we obtain that $\widehat{X}$ is normal.
Equivalently, $X$ is normal.
\end{proof}

\begin{prop}\label{prop:klt-4}
Let $X^\circ=X\backslash \{p\}$.
Forgetting $x$, we obtain a morphism $\mu:X^\circ \to \Pp$, which is an isomorphism on $X^\circ\setminus \mu^{-1}(C^\circ)$.
We have
\begin{equation}\label{eq:aduj-4}
K_{X^\circ}=\mu^*(K_\Pp+C).
\end{equation}
Moreover, $X$ is klt.
\end{prop}
\begin{proof}
On local covers, let $\eta$ be a coordinate volume form, and let $\Omega$ be the residue form on the hypersurface $xf-G=0$.
Since $\partial(xf-G)/\partial x=f$, the residue formula is $\mu^*\eta=\pm f\Omega$.
Taking divisors and descending the equality of rational forms, we obtain \eqref{eq:aduj-4}.

The pair $(\Pp,C)$ is plt near $C^\circ$ since $C^\circ$ is quasi-smooth and $C$ is well-formed.
We have $\mu(X^\circ)\cap C^\circ \subseteq C^\circ\cap(G=0)$.
Since $G|_C\not\equiv 0$, the generic point of $C^\circ$ is not contained in $\mu(X^\circ)$.
Hence the valuation $\mult_C$, which is the unique divisorial valuation with zero log discrepancy with respect to $(\Pp,C)$ near $C^\circ$, has no center on $X^\circ$.
Then $X^\circ$ is klt near $\mu^{-1}(C^\circ)$.
The complement $X^\circ\setminus\mu^{-1}(C^\circ)$ is isomorphic to an open subset of the toric variety $\Pp$, hence klt. Since $X$ is klt at $p$, $X$ is klt.
\end{proof}

\begin{lem}\label{lem:G|_C-higher}
There exists a non-empty Zariski open subset $\mathcal{V}$ of the space of coefficients of $h_Q$ such that the following hold for any $h_Q\in\mathcal{V}$.
\begin{enumerate}[(i)]
\item If $n\geq 5$, then $\operatorname{div}_{C^\circ}(G)$ is quasi-smooth.
\item If $n=4$, then $\operatorname{div}_{C^\circ}(G)$ is quasi-smooth away from $P_v$, and $\mult_{P_v}(G|_{C^\circ})=2$.
\end{enumerate}
\end{lem}
\begin{proof}
On local covers, the restriction to $C^\circ$ of the linear system of the divisors $(y^Q-h_Q=0)$ has only one base point, namely $P_v$, by the form of $f$.
By Bertini's theorem, there exists a non-empty Zariski open subset of the space of coefficients of $h_Q$ such that $\operatorname{div}_{C^\circ}(G)$ is smooth away from $P_v$.

On the chart $\{v=1\}$, for $n\geq 5$, $dG_v(P_v)$ and $df_v(P_v)$ are linearly independent by $\coeff_{v^nz_2}(h_Q)\neq 0$.
Hence $\operatorname{div}_{C^\circ}(G)$ is smooth at $P_v$.
For $n=4$, we eliminate $z$ since $\partial f/\partial z(P_v)=1$.
Comparing the weights, we see that
$G=y^{18}-h_{18}$ has no linear term such as $uv^k,wv^k,yv^k$.
Since $G$ has the term $u^2v^4$, we have $\mult_{P_v}(G|_{C^\circ})=2$.
\end{proof}

From now on, we take $h_Q\in\mathcal{V}$, for the subset $\mathcal{V}$ of Lemma~\ref{lem:G|_C-higher}.

\begin{lem}\label{lem:theta/4}
$(C^\circ,\frac{\theta}{4}\operatorname{div}(G))$ is lc.
\end{lem}
\begin{proof}
By Lemma~\ref{lem:G|_C-higher}, $\lct(C^\circ;\operatorname{div}_{C^\circ}(G))\geq \frac{1}{2}$.
Since $\theta/4<1/2$, the pair $(C^\circ,\frac{\theta}{4}\operatorname{div}(G))$ is lc.
\end{proof}

\begin{lem}\label{lem:theta/d}
Let $\sigma$ be a non-zero homogeneous section of $C^\circ$ of degree $d>0$.
Then the pair $(C^\circ,\frac{\theta}{d}\operatorname{div}(\sigma))$ is lc.
\end{lem}
\begin{proof}
On local covers, write the pullback as $\widetilde{\sigma}(y)=\sum_{i=0}^{k}y^i\widetilde{b_i}$, where each $b_i$ is a homogeneous section on $S$ and $\widetilde{b_k}\neq 0$.

Let $V:=\widetilde{S}\times \bA_y^1\times \bA_{\lambda}^1$, and let
$$
\sigma_\lambda(y):=\sum_{i=0}^{k}\lambda^{k-i}y^i\widetilde{b_i}
$$
on $V$.
Let $T:=(\lambda=0)\cong \widetilde{S}\times \bA_y^1$ in $V$ and $\Delta:=\frac{\theta}{d}\operatorname{div}_V(\sigma_\lambda)$.
When $\lambda=0$, we have
$$
\frac{1}{d}\operatorname{div}_T(\sigma_0)=\frac{k}{d}(y=0)+\frac{d-k}{d}\left( \frac{1}{d-k}\operatorname{div}_T(\widetilde{b_k})\right)
$$
(when $k=d$, the second term vanishes).
Since $\frac{1}{d-k}\operatorname{div}(b_k)\sim_\Qq H_S$, $(S,\frac{\theta}{d-k}\operatorname{div}(b_k))$ is lc by Proposition~\ref{prop:alpha-S} and $\theta<1$.
Hence $(\widetilde{S},\frac{\theta}{d}\operatorname{div}(\widetilde{b_k}))$ is lc.
Since
\begin{equation}\label{eq:delta_T}
\Delta|_T=\frac{\theta k}{d}(\widetilde{S}\times \{0\})+\frac{d-k}{d}\left( \frac{\theta}{d-k}\operatorname{div}_T(\widetilde{b_k})\right),
\end{equation}
the pair $(T,\Delta|_T)$ is lc.
The divisor $T$ is a Cartier prime divisor on $V$, and $T\nsubseteq \Supp \Delta$.
By inversion of adjunction \cite[Theorem]{Kaw07}, $(V,T+\Delta)$ is lc near $T$.
In particular, $(V,\Delta)$ is lc near any point $(s_0,0,0)\in T$.
For $\lambda\neq 0$, we have $\sigma_\lambda(y)
=\lambda^k\widetilde\sigma(y/\lambda)$.
Hence the morphism $(s,y,\lambda) \rightarrow ((s,y/\lambda),\lambda)$ induces an isomorphism of pairs
$$
\phi:\left( V\setminus T,\frac{\theta}{d}\operatorname{div}(\sigma_\lambda)\right)
\rightarrow
\left( \widetilde{C},\frac{\theta}{d}\operatorname{div}(\widetilde{\sigma})\right) \times \mathbb{G}_m.
$$

For any point $q=(s_0,y_0)\in \widetilde{C}$, let $\Gamma_q:\bA_\lambda^1\to V$ be the morphism defined by $\lambda \rightarrow (s_0,\lambda y_0,\lambda)$.
Since $\Gamma_q(0)=(s_0,0,0)\in T$, there exists a neighborhood $\mathcal{U}$ of $(s_0,0,0)$ in $V$ on which $(V,\Delta)$ is lc, and $\Gamma_q(\lambda_0)\in \mathcal{U}\setminus T$ for any $0<\lvert\lambda_0\rvert\ll 1$.
Then $(V,\Delta)$ is lc near $\Gamma_q(\lambda_0)$.
Since $\phi(\Gamma_q(\lambda_0))=(q,\lambda_0)$, the pair $(\widetilde{C},\frac{\theta}{d}\operatorname{div}(\widetilde{\sigma}))$ is lc near $q$.
Thus $(\widetilde{C},\frac{\theta}{d}\operatorname{div}(\widetilde{\sigma}))$ is lc on any local cover, and hence $(C^\circ,\frac{\theta}{d}\operatorname{div}(\sigma))$ is lc by Lemma~\ref{lem:finite-cover}.
\end{proof}

\begin{prop}\label{prop:lc-F-4}
Let $F:=(f=0)\subset X$. Then $(X,\theta D)$ is lc near $F$.
\end{prop}
\begin{proof}
We first show that $(X^\circ,\frac{\theta}{R}F)$ is lc near $F\setminus \{p\}$.
Since $R\geq a$, $(C^\circ,\frac{\theta}{R}\operatorname{div}(G))$ is lc by Lemma~\ref{lem:theta/4}.
Hence $(\Pp,C+\frac{\theta}{R}\operatorname{div}(G))$ is lc near $C^\circ$.
By \eqref{eq:aduj-4}, we have
$$
K_{X^\circ}+\frac{\theta}{R}\mu^*\operatorname{div}(G)=\mu^*\Big(K_\Pp+C+\frac{\theta}{R}\operatorname{div}(G)\Big).
$$
It follows that $(X^\circ,\frac{\theta}{R}\mu^*\operatorname{div}(G))$ is lc near $F\setminus \{p\}$.
Since $\mu^*\operatorname{div}(G)=\operatorname{div}_X(xf)\geq F$, the pair $(X^\circ,\frac{\theta}{R}F)$ is lc near $F\setminus \{p\}$.

Write $D=\frac{1}{m}\operatorname{div}(s)$ for some integer $m>0$ and $s\in H^0(X,\Oo_X(m))$.
If $f\mid s$, write $s=f^ks_0$. Then $\operatorname{div}(s_0)\sim_\Qq(m-kR)H_X$, and
$$
D=\frac{k}{m}F+\frac{1}{m}\operatorname{div}(s_0)
=\frac{kR}{m}\left( \frac{1}{R}F\right) +\frac{m-kR}{m}\left( \frac{1}{m-kR}\operatorname{div}(s_0)\right) .
$$
When $m=kR$, the second term vanishes.
By convexity of lc boundaries, it is enough to consider the case $f\nmid s$.
Write $s=\sum_{i=0}^{t}x^is_i$, where $\deg(s_i)=m-ai$ and $t\leq m/a$.
We may further assume that $f\nmid s_i$ for any $i>0$: if $f\mid s_i$, we can combine $x^is_i$ and $x^{i-1}s_{i-1}$, since $xf=G$ on $X$.
Let
\begin{equation}\label{eq:B}
\widehat{s}=\sum_{i=0}^{t}G^if^{t-i}s_i\in H^0\left( \Pp,\Oo_{\Pp}(m+tR)\right),\quad B:=\frac{1}{m}\operatorname{div}_{\Pp}(\widehat{s}).
\end{equation}
Restricting $\widehat{s}$ to $X$ and $C$, respectively, we get
$\widehat{s}|_X=f^ts$ and $\widehat{s}|_C=G^ts_t \neq 0$.
On the one hand, $\widehat{s}|_X=f^ts$ implies that
\begin{equation}\label{eq:mu-B}
\mu^*B=\frac{t}{m}F+D.
\end{equation}
On the other hand, $\widehat{s}|_C=G^ts_t\neq 0$ implies that $C\nsubseteq \Supp B$ and
$$
\theta B|_{C^\circ}=\frac{at}{m}\left( \frac{\theta}{a}\operatorname{div}_{C^\circ}(G)\right)+\frac{m-at}{m}\left( \frac{\theta}{m-at}\operatorname{div}_{C^\circ}(s_t)\right) .
$$
When $m=at$, the second term vanishes.
Hence $(C^\circ, \theta B|_{C^\circ})$ is lc by Lemmas~\ref{lem:theta/4} and~\ref{lem:theta/d}, and $(\Pp,C+\theta B)$ is lc near $C^\circ$ by inversion of adjunction.
By \eqref{eq:aduj-4} and \eqref{eq:mu-B}, we have
$$
K_{X^\circ}+\frac{t\theta}{m}F+\theta D=\mu^*(K_\Pp+C+\theta B),
$$
which implies that $(X^\circ,\frac{t\theta}{m}F+\theta D)$ is lc near $\mu^{-1}(C^\circ)$.
Therefore,
$(X,\theta D)$ is lc near $F\setminus\{p\}$ since $F\setminus\{p\}\subset \mu^{-1}(C^\circ)$.
Since $(X,\theta D)$ is also lc at $p$, the proposition follows.
\end{proof}

\begin{lem}\label{lem:Theta}
Assume that
\begin{equation}\label{eq:Theta}
\Theta:=\sum_i c_i+b- \max_i\{c_i,b\}-\frac{\theta Q}{a}>0.
\end{equation}
Then for any $0\leq c<\theta$, the set $\Nklt(X,cD)$ contains no isolated point outside $F$.
\end{lem}
\begin{proof}
Let $q\notin F$ be an isolated point of $\Nklt(X,cD)$.
Since $x=G/f$ near $q$, the map $\mu:X^\circ\longrightarrow \Pp$ induces an isomorphism of germs
$$
(X,cD,q)\cong (\Pp,cB,\mu(q)),
$$
where $B$ is as in \eqref{eq:B}.
Now $cB\sim_\Qq\frac{c(m+tR)}{m}H_{\Pp}$, where $\frac{c(m+tR)}{m}\leq \frac{\theta Q}{a}$.
Therefore, $\mu(q)$ is an isolated point of $\Nklt(\Pp,cB)$.
The orbifold index $\rho$ of $\mu(q)$ satisfies $\rho \leq \max_i\{c_i,b\}$, and $-K_\Pp\sim_\Qq\kappa H_\Pp$ with $\kappa=\sum_i c_i+b$.
Hence $\kappa-\rho-d\geq \Theta>0$ for $d:=\frac{c(m+tR)}{m}$, which contradicts Corollary~\ref{cor:nadel}.
\end{proof}

\begin{prop}\label{prop:theta}
$(X,\theta D)$ is lc.
Moreover, $\alpha(X)= \theta$.
\end{prop}
\begin{proof}
By Proposition~\ref{prop:lc-F-4}, $(X,cD)$ is klt near $F$ for any $c<\theta$, that is,
$$
\Nklt(X,cD)\cap \Supp F=\varnothing.
$$
Since $F$ is an ample $\Qq$-Cartier divisor on $X$, $\Nklt(X,cD)$ has no positive-dimensional component.
In this case, \eqref{eq:Theta} reads
$$
\Theta=(R+1)-M-\frac{\frac{R}{Q}\times Q}{4}=n+\frac{1}{2}>0.
$$
Hence $\Nklt(X,cD)$ contains no isolated point by Lemma~\ref{lem:Theta}, so $(X,cD)$ is klt for any $c<\theta$. Therefore, $(X,\theta D)$ is lc.
Hence $\alpha(X) \geq \theta$.
Conversely, $\alpha(X)\leq\alpha_p(X)=\theta$.
\end{proof}

\begin{proof}[Proof of Theorem~\ref{thm:main-ge4}]
$X$ is $\Qq$-Fano by Proposition~\ref{prop:klt-4}, and $\alpha(X)=\theta$ by Proposition~\ref{prop:theta}, that is,
$$
\alpha(X)=\frac{2n-1}{2n+1}\in \left(\frac{n-1}{n},\frac{n}{n+1}\right).
$$
By \eqref{eq:alpha-delta} and $\delta(X)\leq\delta_p(X)=\frac{(n+1)R}{nQ}$, we obtain
$$
\delta(X)=\frac{n+1}{n}\cdot\frac{2n-1}{2n+1}<1.
$$
Hence $X$ is K-unstable by Theorem~\ref{thm:FL-criterion}.
\end{proof}

\section{Surface example}\label{sec:surface}

Let $X$ be the degree-$20$ hypersurface
$$
X=(x(u^2+v^2w)=w^5+v^4)\subset \Pp(6,7,5,4)_{x,u,v,w}.
$$
Then $-K_X\sim_\Qq 2H_X$ is ample.
For convenience, we write $f=u^2+v^2w$ and $G=w^5+v^4$.

\begin{prop}\label{prop:plt-2}
There exists a primitive weighted blow-up $\sigma:Y\to X$ at $p=P_x$ with weight
$$
\mathbf{w}=(0,5,4,2)
$$
on the standard chart $\{x=1\}$ over $\mu_6$.
Let $E\subset Y$ and $E'\subset\widetilde{Y}$ denote the exceptional prime divisors, where $\widetilde{\sigma}:\widetilde{Y}\to\widetilde{X}$ is the weighted blow-up on the local cover $\pi:\widetilde{X}\to X$ over $\mu_6$.
We have the commutative diagram
$$
\begin{tikzcd}
(E'\subset\widetilde{Y}) \arrow[d, "\widetilde\sigma"'] \arrow[r, "q"] & (E\subset Y) \arrow[d, "\sigma"] \\
(\widetilde{p}\in\widetilde{X}) \arrow[r, "\pi"']                                    & (p\in X)
\end{tikzcd}
$$
Then the following hold.
\begin{enumerate}[(i)]
\item The exceptional divisor on the cover is
$$
E'=(u^2+v^2w-w^5=0)\subset\Pp(5,4,2).
$$
\item The quotient map $q$ has degree $6$, and $q^*E=3E'$.
\item We have
$$
(E,\Diff_E(0))\cong \left(\Pp^1,\frac78P_\infty+\frac12P_0+\frac12P_1\right).
$$
\end{enumerate}
\end{prop}
\begin{proof}
On the standard chart $\{x=1\}$ over $\mu_6$, take the weighted blow-up of the origin with weights $(5,4,2)$.
We have
$$
\operatorname{wt}_{\mathbf{w}}(u^2)=\operatorname{wt}_{\mathbf{w}}(v^2w)=\operatorname{wt}_{\mathbf{w}}(w^5)=10<16=\operatorname{wt}_{\mathbf{w}}(v^4).
$$
Hence the exceptional divisor on the cover is
$$
E'=(u^2+v^2w-w^5=0)\subset\Pp(5,4,2),
$$
which is integral.
Let $R=\mathbb{C}[u,v,w]/(u^2+v^2w-w^5)$, graded by the weights $(5,4,2)$. The second and fourth Veronese subrings of $R$ are $R^{(2)}=\mathbb{C}[v,w]$ and $R^{(4)}=\mathbb{C}[v,w^2]$.
We have natural isomorphisms
$$
E'=\proj R=\proj R^{(4)}\cong \proj \mathbb{C}[v,w^2]\cong \Pp^1_{z},
$$
where $z=v/w^2$ is a coordinate on the chart $\{w\neq 0\}$.
The residual $\mu_6$-action sends $z$ to $\zeta^3z$, where $\zeta\in \mu_6$.
Hence $E'\to E$ is a double cover given by $z\rightarrow z^2$, and $E\cong \Pp^1$.
Therefore $q^*E=3E'$, since
$$
\deg(q)=e(E'/E)\cdot [\mathbb{C}(E'):\mathbb{C}(E)]=2e(E'/E)=6.
$$
On the chart $\{w=1\}$, $E'$ is defined by $u^2+v^2-1$.
Since $v$ is a function of $u$, the non-trivial element of $\mu_2$ sends $u\rightarrow -u$, and it fixes $(0, \pm 1,1)$, which correspond to $P'_{\pm 1}$.
The local quotient map is given by $u\rightarrow t=u^2$.
On the chart $\{v=1\}$, $E'$ is defined by $u^2+w-w^5$.
Since $w$ is a function of $u$, a generator of $\mu_4$ sends $u\rightarrow \lambda u$, where $\lambda$ is a primitive $4$th root of unity, and it fixes $(0,1,0)$, which corresponds to $P'_{\infty}$.
The local quotient map is given by $u\rightarrow t=u^4$.
Therefore, we obtain that
$$
\Diff_{E'}(0)=
\frac{3}{4}P'_{\infty}+\frac{1}{2}P'_1+\frac{1}{2}P'_{-1}.
$$

Passing to $E$, the double cover $q_E:z\rightarrow z^2$ is ramified exactly at $z=\infty$ and $z=0$, with index $e=2$, and $q(P'_1)=q(P'_{-1})=P_{1}$.
By the Hurwitz formula $K_{E'}=q_E^*K_E+(e-1)P'$ and $q_E^*P=eP'$ at a ramification point $P'$ over $P$, we obtain
$$
\Diff_E(0)=\frac{7}{8}P_{\infty}+\frac{1}{2}P_1+\frac{1}{2}P_0.
$$
We have
$$
\deg(-(K_E+\Diff_E(0)))=2-\frac{7}{8}-\frac{1}{2}-\frac{1}{2}=\frac{1}{8}.
$$
By \cite[Lemma~6.4]{CR15}, we have
$$
\alpha(E,\Diff_E(0))=\frac{1-\max\{7/8,1/2,1/2\}}{1/8}=1.
$$

Finally, $(Y,E)$ is plt near $E$ by inversion of adjunction, and $-E$ is $\sigma$-ample.
\end{proof}

Since $X\cong \proj \mathbb{C}[x,u,v,w]/(xu^2+xv^2w-w^5-v^4)$, the associated graded ring is
$$
\operatorname{gr}^\bullet_F R \cong \frac{\mathbb{C}[x,u,v,w]}{x(u^2+v^2w)-w^5}.
$$
Hence
$$
A_X(E)=\frac{A_{\widetilde{X}}(E')}{3}=\frac{5+4+2-10}{3}=\frac{1}{3},\quad T_H(E)=\frac{4}{15}, \quad\text{and}\quad S_H(E)=\frac{53}{315}.
$$

From now on, let $\theta:={A_X(E)}/{T_H(E)}=\frac{5}{4}$, and let $D\geq 0$ be any $\Qq$-divisor on $X$ with $D\sim_\Qq H_X$.
By Propositions~\ref{prop:plt-2} and~\ref{prop:local}, $(X,\theta D)$ is lc at $p$.
Moreover, $X$ is klt at $p$ and
\begin{equation}
\alpha_p(X)=\frac{A_X(E)}{T_X(E)}=\frac{5}{8},\quad
\delta_p(X)=\frac{A_X(E)}{S_X(E)}=\frac{1/3}{2\times (53/315)}=\frac{105}{106}<1.
\end{equation}

For convenience, we write $\Pp=\Pp(7,5,4)$, $C=\{f=0\}\subset \Pp$, and $C^\circ=C\setminus \{P_v,P_w\}$.

\begin{prop}\label{prop:property-X}
$X$ is integral, normal, and well-formed.
\end{prop}
\begin{proof}
Integrality is clear.
The locus of points on $X$ with non-trivial stabilizer in $\Pp(6,7,5,4)$ is contained in $(\{u=v=0\}\cap X)\cup\{P_u\}$, which has codimension $2$.
Hence $X$ is well-formed in $\Pp(6,7,5,4)$.

The singular locus of the affine cone $\widehat{X}\subset \bA^4$ is contained in $\{u=v=w=0\}$.
Since $\widehat{X}$ is a hypersurface, it follows that $\widehat{X}$ is normal.
Equivalently, $X$ is normal.
\end{proof}

\begin{prop}\label{prop:klt-2}
Let $X^\circ=X\backslash \{p\}$.
Forgetting $x$, we obtain a morphism $\mu:X^\circ \to \Pp$, which is an isomorphism on $X^\circ\setminus \mu^{-1}(C^\circ)$.
We have
\begin{equation}\label{eq:aduj-2}
K_{X^\circ}=\mu^*(K_\Pp+C).
\end{equation}
Moreover, $X$ is klt.
\end{prop}
\begin{proof}
The proof of Proposition~\ref{prop:klt-4} works here, with $C^\circ=C\setminus \{P_v,P_w\}$ in place of $C^\circ=C\setminus \{P_y\}$.
\end{proof}

On the local cover $\{v=1\}$ of $\Pp$, we have
$$
C=(w=-u^2),\qquad G|_C=1-u^{10}.
$$
If $v=0$ and $f=0$, then $u=0$, so the only such point is $P_w$.
Hence $C\cap(G=0)$ is contained in $(v=1)$ and consists of the $10$ simple roots of $1-u^{10}$.
In particular, $\operatorname{div}_C(G)$ is reduced.
The points of $C$ with non-trivial stabilizer in $\Pp$ are $P_v$ and $P_w$.
Hence $C^\circ$ is well-formed.

\begin{lem}\label{lem:theta/6}
$(C^\circ,\frac{\theta}{6}\operatorname{div}(G))$ is lc.
\end{lem}
\begin{proof}
Since $\operatorname{div}_C(G)$ is reduced, $\lct(C^\circ;\operatorname{div}_{C^\circ}(G))\geq 1$.
Since $\theta/6<1$, the pair $(C^\circ,\frac{\theta}{6}\operatorname{div}(G))$ is lc.
\end{proof}

\begin{lem}\label{lem:theta/d-2}
Let $\sigma$ be a non-zero homogeneous section of $C^\circ$ of degree $d>0$.
Then $(C^\circ,\frac{\theta}{d}\operatorname{div}(\sigma))$ is lc.
\end{lem}
\begin{proof}
On the chart $\{v=1\}$, we have $C=(w=-u^2)$.
Any homogeneous monomial $u^iv^jw^k$ of degree $d$ restricts to $\pm u^{i+2k}$, with $2(i+2k)\leq d$.
It follows that the multiplicity of $\sigma|_{C^\circ}$ at any point is at most $d/2$.
Since $\theta<2$, the pair $(C^\circ,\frac{\theta}{d}\operatorname{div}(\sigma))$ is lc.
\end{proof}

Using Lemmas~\ref{lem:theta/6} and~\ref{lem:theta/d-2}, \eqref{eq:aduj-2}, and $14>6$ in place of Lemmas~\ref{lem:theta/4} and~\ref{lem:theta/d}, \eqref{eq:aduj-4}, and $R\geq a$, the proof of Proposition~\ref{prop:lc-F-4} shows the following.

\begin{prop}\label{prop:lc-F-2}
Let $F:=(f=0)\subset X$. Then $(X,\frac{5}{4} D)$ is lc near $F$.
\end{prop}

In this case, \eqref{eq:Theta} reads $\Theta=16-7-\frac{\frac{5}{4}\times 20}{6}=\frac{29}{6}>0$, and the proof of Proposition~\ref{prop:theta}, with Proposition~\ref{prop:lc-F-2} in place of Proposition~\ref{prop:lc-F-4}, shows the following.

\begin{prop}\label{prop:theta-2}
$(X,\frac{5}{4}D)$ is lc.
Moreover, $\alpha(X)= \frac{\theta}{2}$.
\end{prop}

\begin{proof}[Proof of Theorem~\ref{thm:main-2}]
$X$ is $\Qq$-Fano by Proposition~\ref{prop:klt-2}, and $\alpha(X)=\frac{\theta}{2}$ by Proposition~\ref{prop:theta-2}, that is,
$$
\alpha(X)=\frac{5}{8}\in \left(\frac{1}{2},\frac{2}{3}\right).
$$
By \eqref{eq:alpha-delta} and $\delta(X)\leq\delta_p(X)=\frac{105}{106}$, we have
$$
\delta(X)\in\left[\frac{15}{16},\frac{105}{106}\right].
$$
In particular, $\delta(X)<1$, and $X$ is K-unstable by Theorem~\ref{thm:FL-criterion}.
\end{proof}

\section{Threefold example}\label{sec:threefold}

Let $X$ be the degree-$20$ hypersurface
$$
X=(x(uw^2+v^2w+u^4v)=y^5+v^4+u^4y^2+vwy^2)\subset \Pp(3,3,5,7,4)_{x,u,v,w,y}.
$$
Then $-K_X\sim_\Qq 2H_X$ is ample.
For convenience, we write $f=uw^2+v^2w+u^4v$, $G=y^5+v^4+u^4y^2+vwy^2$, $W=\Pp(3,5,7)$, and $S=(f=0)\subset W$.

\begin{lem}
$S$ is integral and quasi-smooth in $W$.
\end{lem}
\begin{proof}
This follows from a direct calculation.
\end{proof}

\begin{prop}\label{prop:alphaW-3}
Let $\Delta:=(1-\frac{1}{5})S$. Then $\alpha(W,\Delta)\geq 1$.
\end{prop}
\begin{proof}
We have $-K_W-\Delta\sim_\Qq \frac{7}{5} H_W$.
It suffices to show that $(W,\Delta+\frac{7}{5} D)$ is lc for any $\Qq$-divisor $D\geq 0$ with $D\sim_\Qq H_W$.
Write
$$
D=\frac{\gamma}{17}S+(1-\gamma)D_0,\quad 0\leq \gamma \leq 1.
$$
When $\gamma=1$, $(W,\Delta+\frac{7}{5}D)=(W,\frac{15}{17}S)$ is lc since $S$ is quasi-smooth in $W$.
By convexity of lc boundaries, it is enough to consider the case $S\nsubseteq \Supp D$.
Write $D=\frac{1}{m}\operatorname{div}(s)$ for some $m>0$ and $s\in H^0(W,\Oo_W(m))$, and let $B:=\frac{7}{5}D$.
Since $W=\Pp(3,5,7)$, the degree of $s$ as a polynomial, with all variables of degree $1$, is at most $\frac{m}{3}$.
Hence, for any point $q\in W$,
$$
\mult_{\widetilde{q}}\widetilde{B}
=\frac{7}{5}\mult_{\widetilde{q}}\widetilde{D}
\leq \frac{7}{5} \cdot \frac{1}{m} \cdot \frac{m}{3}=\frac{7}{15}.
$$
Moreover,
$$
(\widetilde{B} \cdot \widetilde{S})_{\widetilde{q}}
\leq 7(B \cdot S)_q\leq 7(B \cdot S)
=7\cdot\frac{7}{5}\cdot 17\cdot H_W^2=\frac{119}{75}.
$$
By \cite[Theorem~1.11]{HJL22}, we obtain
\begin{align*}
\lct(W\ni q,B;S)
&= \lct(\widetilde{W}\ni\widetilde{q},\widetilde{B};\widetilde{S})
\geq \min\left\{1,1+\frac{\mult_{\widetilde{q}}\widetilde{B}}{(\widetilde{B}\cdot \widetilde{S})_{\widetilde{q}}}-\mult_{\widetilde{q}}\widetilde{B}\right\} \\
&\geq \min \left\{1,1+\frac{x}{y}-x\mid 0\leq x\leq \frac{7}{15},\,0< y\leq \frac{119}{75}\right\}\\
&= \frac{211}{255}>\frac{4}{5}. \qedhere
\end{align*}
\end{proof}

Since $X\cong\proj \mathbb{C}[x,u,v,w,y]/(xf-G)$, the associated graded ring is
$$
\operatorname{gr}^\bullet_F R \cong \frac{\mathbb{C}[x,u,v,w,y]}{x(uw^2+v^2w+u^4v)-y^5}.
$$
By Proposition~\ref{prop:plt-3,4}, there exists a weighted plt blow-up at $p=P_x$ with weight $\mathbf{w}=(0,15,25,35,17)$ such that $(E,\Diff_E(0))\cong (W,\Delta)$.
By \eqref{eq:ST-1}, we have
\begin{gather*}
A_X(E)= \frac{5\times (3+5+7)+(1-5)\times 17}{3}=\frac{7}{3},\\
T_X(E)=2T_H(E)=\frac{10}{3}, \quad\text{and}\quad S_X(E)=2S_H(E)=\frac{5}{2}.
\end{gather*}

From now on, let $\theta:={A_X(E)}/{T_H(E)}=\frac{7}{5}$, and let $D\geq 0$ be any $\Qq$-divisor on $X$ with $D\sim_\Qq H_X$.
By Propositions~\ref{prop:local} and~\ref{prop:alphaW-3}, $(X,\theta D)$ is lc at $p$.
Moreover, $X$ is klt at $p$ and
\begin{equation}
\alpha_p(X)=\frac{A_X(E)}{T_X(E)}=\frac{7}{10},\quad
\delta_p(X)=\frac{A_X(E)}{S_X(E)}=\frac{14}{15}<1.
\end{equation}

For convenience, we write $\Pp=\Pp(3,5,7,4)$, $C=\{f=0\}\subset \Pp$, and $C^\circ=C\setminus \{P_y\}$.
The locus of points on $C$ with non-trivial stabilizer in $\Pp$ is $\{P_y,P_u,P_v,P_w\}$. Hence $C$ is well-formed.

\begin{prop}\label{prop:property-X-3}
$X$ is integral, normal, and well-formed.
\end{prop}
\begin{proof}
Integrality is clear.
The gcd of the weights after removing any two is $1$, so $X$ is well-formed in $\Pp(3,3,5,7,4)$.
As in Proposition~\ref{prop:X}, $X$ is normal.
\end{proof}

\begin{prop}\label{prop:klt-3}
Let $X^\circ=X\backslash \{p\}$.
Forgetting $x$, we obtain a morphism $\mu:X^\circ \to \Pp$, which is an isomorphism on $X^\circ\setminus \mu^{-1}(C^\circ)$.
We have
\begin{equation}\label{eq:aduj-3}
K_{X^\circ}=\mu^*(K_\Pp+C).
\end{equation}
Moreover, $X$ is klt.
\end{prop}
\begin{proof}
The proof of Proposition~\ref{prop:klt-4} works here.
\end{proof}

Let $F:=(f=0)\subset X$, $F_v := (u = w = 0) \cap F$, $F_w := (u = v = 0) \cap F$, and $F' := F \setminus (F_v \cup F_w)$.
Similarly, let $C_v := (u = w = 0) \cap C$, $C_w := (u = v = 0) \cap C$, $C' := C^\circ \setminus (C_v \cup C_w)$, and $S' := S \setminus \{P_v,P_w\}$.
Since $F=F'\cup F_v \cup F_w$, it suffices to show that $(X,\theta D)$ is lc near $F'$, $F_v$, and $F_w$ (Propositions~\ref{prop:lc-F-3.1}, \ref{prop:lc-F-3.2}, and~\ref{prop:lc-F-3.3}).

\begin{lem}\label{lem:theta/3}
$(C',\frac{\theta}{3}\operatorname{div}(G))$ is lc.
\end{lem}
\begin{proof}
On the local cover $\{v=1\}$ of $\Pp$, we have $G=y^2(y^3+(u^4+w))+1$.
Then $y\neq 0$ when $G=0$.
If $G_y= 5y^4+2(u^4+w)y=0$, then $u^4+w=-\frac{5}{2}y^3$, hence $G_{yy}=15y^3\neq 0$.
Therefore, $\mult_q (G|_C) \leq 2$ on $\{v=1\}$.
If $v=0$, then $C\cap(v=0)=(uw^2=0)$, and $\operatorname{div}_{C}(G)$ has two singular points $P_u$ and $P_w$ there, with $\mult_{P_u}(G|_C)=2$ and $\mult_{P_w}(G|_C)=3$.
Hence $\lct(C';\operatorname{div}_{C'}(G))\geq \frac{1}{2}$.
Since $\theta/3<1/2$, the pair $(C',\frac{\theta}{3}\operatorname{div}(G))$ is klt.
\end{proof}

\begin{lem}\label{lem:theta/d-3}
Let $\sigma$ be a non-zero homogeneous section of $C'$ of degree $d>0$.
Then the pair $(C',\frac{\theta}{d}\operatorname{div}(\sigma))$ is lc.
\end{lem}
\begin{proof}
We follow the proof of Lemma~\ref{lem:theta/d}, with $F'$, $C'$, and $S'$ in place of $F$, $C^\circ$, and $S$.
Since $\deg y=4$, the second term of \eqref{eq:delta_T} becomes
$$
\frac{d-4k}{d}\left( \frac{\theta}{d-4k}\operatorname{div}_T(\widetilde{b_k})\right).
$$
Hence it suffices to show that $\left(\widetilde{S'},\frac{\theta}{d-4k}\operatorname{div}(\widetilde{b_k})\right)$ is lc.
Let $m:=d-4k$, the degree of $b_k$.
For any $q\in S'$, we have $\rho_q\leq 3$ and
\begin{align*}
\mult_{\widetilde{q}}\big(\operatorname{div}_{\widetilde{S'}}(\widetilde{b_k})\big)
&\leq \big(\operatorname{div}_{\widetilde{W}}(\widetilde{b_k})\cdot \widetilde{S}\big)_{\widetilde{q}}
\leq 3\big(\operatorname{div}_W(b_k)\cdot S\big)_q \\
&\leq 3\big(mH_W\cdot 17H_W\big)
= \frac{17m}{35} < \frac{5m}{7}.
\end{align*}
Thus $\lct(\widetilde{S'};\operatorname{div}(\widetilde{b_k}))>\frac{7}{5m}$, so $\left(\widetilde{S'},\frac{\theta}{d-4k}\operatorname{div}(\widetilde{b_k})\right)$ is lc since $\frac{\theta}{d-4k}=\frac{7}{5m}$.
The rest of the proof of Lemma~\ref{lem:theta/d} works here.
\end{proof}

With $F'$ and $C'$ in place of $F$ and $C^\circ$, and using Lemmas~\ref{lem:theta/3} and~\ref{lem:theta/d-3}, \eqref{eq:aduj-3}, and $17>3$, the proof of Proposition~\ref{prop:lc-F-4} shows the following.

\begin{prop}\label{prop:lc-F-3.1}
$(X,\frac{7}{5}D)$ is lc near $F'$.
\end{prop}

\begin{prop}\label{prop:lc-F-3.2}
$(X,\frac{7}{5} D)$ is lc near $F_v$.
\end{prop}
\begin{proof}
Let $U:=(u=0)\cap X=\{xv^2w=y^5+v^4+vwy^2\}$. Then $U$ is smooth near $F_v\setminus\{p\}$, although $U$ is not normal.
Possibly replacing $U$ with the normalization of $U$, which does not change $U$ near $F_v\setminus\{p\}$, we may assume that $U$ is normal.
Write
$$
D=3a \cdot \frac{U}{3}+(1-3a)D_0,\quad 0\leq a\leq \frac{1}{3}.
$$
By convexity of lc boundaries, it is enough to consider the case $U\nsubseteq \Supp D$.
Let $D_U:=D|_U$, and write
$$
D_U=7b\cdot\frac{F_v}{7}+(1-7b)D_{U_0},\quad 0\leq b\leq \frac{1}{7}.
$$
It is enough to consider the case $F_v \nsubseteq \Supp D_U$.
Since $U\sim_{\Qq} 3H_X$ and $F_v=U\cap (w=0)\sim_{\Qq}7H_U$, we have $H_U^2=\frac{1}{21}$ and $(H_U\cdot F_v)=\frac{1}{3}$.
For any point $q\in F_v \setminus \{p\}$, we have
$$
\mult_q (D_U)\leq (D_U\cdot F_v)_q \leq (H_U\cdot F_v)=\frac{1}{3}.
$$
Hence $(U,\frac{7}{5}D_U)$ is lc near $F_v\setminus\{p\}$, since $3>\frac{7}{5}$.
Thus $(X,\frac{7}{5}D+U)$ is lc near $F_v\setminus \{p\}$ by inversion of adjunction. Since $(X,\frac{7}{5} D)$ is also lc at $p$, the pair $(X,\frac{7}{5} D)$ is lc near $F_v$.
\end{proof}

\begin{prop}\label{prop:lc-F-3.3}
$(X,\frac{7}{5} D)$ is lc near $F_w$.
\end{prop}
\begin{proof}
Let $H:=x(uw^2+v^2w+u^4v)-y^5-v^4-u^4y^2-vwy^2$.
Write $D=\frac{1}{m}\operatorname{div}(s)$ for some integer $m>0$ and $s\in H^0(X,\Oo_X(m))$.
Let $N:=m+1$, and consider the weight
$$
\mathbf{r}=(-1,5N+1,3N,0,N)_{(x,u,v,w,y)}.
$$
Choose a lift $\widetilde{s}\in \mathbb{C}[x,u,v,w,y]_m$ of $s$ such that $\gamma:=\operatorname{wt}_{\mathbf{r}}(\widetilde{s})$ is maximal among the $\mathbf{r}$-weights of lifts of $s$.
Let $\widetilde{s_0}:=\operatorname{in}_\mathbf{r}(\widetilde{s})$ be the $\mathbf{r}$-weighted initial part of $\widetilde{s}$, and let $s_w:=\widetilde{s}|_{w=1}$ and $s_0:=\widetilde{s_0}|_{w=1}$.
Let
$$
s_\epsilon:=\epsilon^{-\gamma}s_w(\epsilon^{-1}x,\epsilon^{5N+1}u,\epsilon^{3N}v,\epsilon^{N}y).
$$
Then $s_\epsilon=s_0+\epsilon(\cdots)$.
Let $H_0:= \operatorname{in}_\mathbf{r}(H)$. Then $H_0\nmid \widetilde{s_0}$: if $\widetilde{s_0}=A\,H_0$, then $\widetilde{s}-A\,H$ is a lift of $s$ with strictly larger $\mathbf{r}$-weight than $\widetilde{s}$.
Moreover, $H_0|_{w=1}=xu-y^2(v+y^3)\nmid s_0$.

On the local cover $\{w=1\}$, we have $\widetilde{F_w}=\{(x,0,0,0)\}$ and
$$
\widetilde{X}=(x(u+v^2+u^4v)=y^5+v^4+(u^4+v)y^2)\subset \bA_{x,u,v,y}^4.
$$
Computing the $\mathbf{r}$-weights of the monomials of $H$, we see that the transformation
$$
(x,u,v,y)\rightarrow (\epsilon^{-1}x,\epsilon^{5N+1}u,\epsilon^{3N}v,\epsilon^{N}y)
$$
on $\widetilde{X}$ induces the flat family
$$
\mathfrak{X}=
\left\{ xu-y^2(v+y^3)+\epsilon^{N-1}xv^2-\epsilon^{7N}v^4-\epsilon^{17N+4}u^4y^2+\epsilon^{18N+3}xu^4v=0
\right\}.
$$
We have $\mathfrak{X}_\epsilon \cong \widetilde{X}$ for $\epsilon \neq 0$, and $\mathfrak{X}_0 \cong (xu=y^2(v+y^3))=:Z$.
Since $H_0|_{w=1}\nmid s_0$, we have $s_0|_Z\not\equiv 0$. Moreover, the central fibre $Z$ is integral and normal.
Any monomial $x^iu^jv^aw^by^c$ of $\widetilde{s}$ satisfies $3i+3j+5a+7b+4c=m$, and
$$
\operatorname{wt}_{\mathbf{r}}(x^iu^jv^aw^by^c)=N(5j+3a+c)+(j-i).
$$
Since $\lvert j-i\rvert\leq i+j\leq m/3$, the monomials achieving the minimal $\mathbf{r}$-weight have equal values of $5j+3a+c$ and of $j-i$.

By symmetry of $x$ and $u$, it suffices to treat the case $j\ge i$.
Let $k:=j-i$ and $h:=y^2(v+y^3)$.
On $Z$, $x^iu^jv^aw^by^c=u^kh^iv^ay^c$.
Then
$$
s_0|_Z=u^kP(v,y),\quad P(v,y)=\sum \tau h^iv^ay^c\ (\tau\neq 0).
$$
Assign the weights $(3,1)$ to $(v,y)$. Then $\operatorname{wt}_{(3,1)}(h)=5$.
Let $T:=v/y^3$. Then $h=y^5(T+1)$.
Let $d:=\operatorname{wt}_{(3,1)}(P(v,y))=5i+3a+c$, and write
$$
P(v,y)=y^dQ(T),\quad Q(T)=\sum \tau T^a(T+1)^i\ (\tau\neq 0).
$$
Let $M:=m-3k$. Then $6i+5a+4c\leq 3(k+i)+3i+5a+4c-3k+7b\leq M$.
When $M>0$, we have
\begin{gather*}
6d = 30i + 18a + 6c \le 5(6i + 5a + 4c) \le 5M,\\
d':=\deg_T(Q)\leq \max\{a+i\}\le\tfrac{1}{5}(6i+5a+4c)\le\tfrac{M}{5},\\
\text{and}\quad 5d-3M\le(25i+15a+5c)-(18i+15a+12c)=7(i-c).
\end{gather*}
That is,
$$
d\leq \frac{5}{6}M,\quad d'\leq \frac{M}{5},\quad\text{and}\quad 5d - 3M\leq 7(i-c).
$$
Let $l:=\max\{0,\lceil\frac{5d-3M}{7}\rceil\}$. Then each $T^a(T+1)^i$ is divisible by $(T+1)^l$, so $d'\geq l$.
Hence
$$
r:=\mult_{\{y=0\}}(P)=d-3d'\leq \min\left\{ d,\frac{9M-8d}{7} \right\} \leq \frac{3}{5}M.
$$
By factoring $P$ into linear factors over $\mathbb{C}$,
$$
P(v,y)=c_0 y^d \prod_\lambda (T-\lambda)^{m_\lambda}
=c_0 y^r\prod_\lambda (v-\lambda y^3)^{m_\lambda},
$$
where $c_0\in \mathbb{C}^*$.
Hence $m_\lambda\leq \sum_\lambda m_\lambda = d'\leq M/5$.

Let $\sigma:Y\to\bA^2_{v,y}$ be the weighted blow-up of the origin with weights $(3,1)$, and let $P_Y$ be the $\Qq$-divisor such that
$$
K_Y+P_Y=\sigma^*(K_{\bA^2}+\frac{3}{2M}\operatorname{div}(P)).
$$
The support of $P_Y$ consists of the exceptional divisor $E$ and the strict transforms of $\{y=0\}$ and of the curves $\{v-\lambda y^3=0\}$.
The strict transforms of the curves $\{v-\lambda y^3=0\}$ are pairwise disjoint, and each of them intersects $E$ transversally.
The strict transform of $\{y=0\}$ intersects $E$ at the unique singular point $[1,0]$ of $Y$.
The coefficients of $P_Y$ are at most $1$.
The coefficient of $E$ is
$$
\frac{3}{2M}\cdot d-(3+1-1)\leq \frac{3}{2}\times \frac{5}{6}-3 \leq 1,
$$
and the coefficients of the strict transforms of $\{y=0\}$ and $\{v-\lambda y^3=0\}$ are
$$
\frac{3}{2M}\cdot r\leq \frac{3}{2M}\cdot \frac{3M}{5}\leq 1\ \ \text{and}\ \  \frac{3}{2M}\cdot m_{\lambda} \leq \frac{3}{2M}\cdot \frac{M}{5}\leq 1,
$$
respectively.
Although $Y$ is not smooth at $[1,0]$, we can check log canonicity there on the quasi-\'etale $\mu_3$-cover.
It follows that $\big(\mathbb{A}^2,\tfrac{3}{2M}\operatorname{div}(P)\big)$ is lc at the origin.

Let $q:Y'\to \bA^2$ be a log resolution of $(\bA^2,\operatorname{div}(P)+\operatorname{div}(h))$, and let $P_{Y'}$ be the $\Qq$-divisor such that
$$
K_{Y'}+P_{Y'}=q^*(K_{\bA^2}+\frac{3}{2M}\operatorname{div}(P)).
$$
Since $\left(\bA^2,\frac{3}{2M}\operatorname{div}(P)\right)$ is lc at the origin, any component of $P_{Y'}$ near $q^{-1}(0,0)$ has coefficient at most $1$.
Let $Z':=Z\times_{\bA^2}Y'$, and let $p':Z'\to Y'$ and $q':Z'\to Z$ be the projections.
Near any point of $q^{-1}(0,0)$, choose local coordinates $(s,t)$ on $Y'$ such that
$$
\Supp \left( q^*(\operatorname{div}(P)+\operatorname{div}(h))+\operatorname{Ex}(q)\right) \subset \{st=0\}.
$$
Then $q^*h$ can be written as
$$
q^*h=(\text{unit})\,s^at^b\quad \text{for some }\ a,b\geq 0.
$$
Absorbing the unit, $Z'$ is locally isomorphic to $\{xu=s^at^b\}\subset \bA_{x,u,s,t}^4$.
Now $(Z',\operatorname{div}(st))$ is a toric pair.
As $Z$, $Z'$ are hypersurfaces of $\bA_{x,u}^2\times \bA_{v,y}^2$, $\bA_{x,u}^2\times Y'$ respectively, we have
$$
K_{Z'}+p'^*(P_{Y'})=q'^*\left(K_Z+\frac{3}{2M}\operatorname{div}_Z(P)\right).
$$
Since $P_{Y'} \leq \operatorname{div}_{Y'}(st)$, we have $p'^*(P_{Y'}) \leq p'^*(\operatorname{div}_{Y'}(st))$.
Since $(Z',p'^*(\operatorname{div}_{Y'}(st)))$ is a toric pair, it is lc.
Hence $(Z,\frac{3}{2M}\operatorname{div}_Z(P))$ is lc near the origin.
Replacing $v+y^3$ with $v'$, we see that $Z=(xu=y^2v')$ is a toric hypersurface.
Hence $\left(Z,\frac{1}{2}\operatorname{div}_Z(u)\right)$ is lc at the origin, since
$$
\frac{1}{2}\operatorname{div}_Z(u) \leq \operatorname{div}_Z(y)+\frac{1}{2}\operatorname{div}_Z(v').
$$
We have
\begin{equation}\label{eq:M}
\frac{3}{2m}\operatorname{div}_Z(s_0)=\frac{3k}{m}\left(\frac{1}{2}\operatorname{div}_Z(u)\right)+\frac{M}{m}\left(\frac{3}{2M}\operatorname{div}_Z(P)\right),
\end{equation}
so $(Z,\frac{3}{2m}\operatorname{div}_Z(s_0))$ is lc near the origin by convexity of lc boundaries.
Since $Z=\mathfrak{X}_0$ is a Cartier prime divisor on $\mathfrak{X}$ and $Z\nsubseteq \Supp \left( \operatorname{div}_{\mathfrak{X}}(s_\epsilon)\right)$, inversion of adjunction \cite[Theorem]{Kaw07} implies that
$\left(\mathfrak{X},\mathfrak{X}_0+\frac{3}{2m}\operatorname{div}(s_\epsilon)\right)$
is lc near the origin of $\mathfrak{X}$.

For $\epsilon\neq 0$, the morphism
$$
(x,u,v,y,\epsilon) \rightarrow ((\epsilon^{-1}x,\epsilon^{5N+1}u,\epsilon^{3N}v,\epsilon^{N}y),\epsilon)
$$
induces an isomorphism of pairs
$$
\phi:\left(\mathfrak{X}\setminus Z,\frac{3}{2m}\operatorname{div}(s_\epsilon)\right)
\rightarrow
\left(\widetilde{X},\frac{3}{2m}\operatorname{div}(s_w)\right) \times \mathbb{G}_m.
$$

For any point $q=(x_0,0,0,0)\in \widetilde{F_w}$, let $\Gamma_q:\bA_\epsilon^1\to \mathfrak{X}$ be the morphism defined by $\epsilon \rightarrow (\epsilon x_0,0,0,0,\epsilon)$.
Since $\Gamma_q(0)=(0,0,0,0,0)\in Z$, there exists a neighborhood $\mathcal{U}$ of $(0,0,0,0,0)$ in $\mathfrak{X}$ on which $\left(\mathfrak{X},\mathfrak{X}_0+\frac{3}{2m}\operatorname{div}(s_\epsilon)\right)$ is lc, and $\Gamma_q(\epsilon_0)\in \mathcal{U}\setminus Z$ for any $0<\lvert\epsilon_0\rvert\ll 1$.
Then $(\mathfrak{X}\setminus Z,\frac{3}{2m}\operatorname{div}(s_\epsilon))$ is lc near $\Gamma_q(\epsilon_0)$.
Since $\phi(\Gamma_q(\epsilon_0))=(q,\epsilon_0)$, the pair $(\widetilde{X},\frac{3}{2m}\operatorname{div}(s_w))$ is lc near $q$.
Hence $(\widetilde{X},\frac{3}{2m}\operatorname{div}(s_w))$ is lc near $\widetilde{F_w}$.
Since $X$ is well-formed and $\frac{7}{5}<\frac{3}{2}$, the pair $\left(X,\frac{7}{5}D \right)$ is lc near $F_w\setminus\{p\}$. Since $\left(X,\frac{7}{5}D \right)$ is also lc at $p$, it is lc near $F_w$.

When $M=0$, we have $\frac{3}{2m}\operatorname{div}_Z(s_0)=\frac{1}{2}\operatorname{div}_Z(u)$, so the term $\frac{M}{m}\left(\frac{3}{2M}\operatorname{div}_Z(P)\right)$ in \eqref{eq:M} is absent, and the argument above goes through for this case as well.
\end{proof}

\begin{cor}\label{cor:lc-F-3}
$(X,\frac{7}{5} D)$ is lc near $F$.
\end{cor}
\begin{proof}
Since $F=F'\cup F_v\cup F_w$, this follows from Propositions~\ref{prop:lc-F-3.1}, \ref{prop:lc-F-3.2}, and~\ref{prop:lc-F-3.3}.
\end{proof}

In this case, \eqref{eq:Theta} reads $\Theta=19-7-\frac{\frac{7}{5}\times 20}{3}=\frac{8}{3}>0$, and the proof of Proposition~\ref{prop:theta}, with Corollary~\ref{cor:lc-F-3} in place of Proposition~\ref{prop:lc-F-4}, shows the following.

\begin{prop}\label{prop:theta-3}
$(X,\theta D)$ is lc.
Moreover, $\alpha(X)= \frac{\theta}{2}$.
\end{prop}

\begin{proof}[Proof of Theorem~\ref{thm:main-3}]
$X$ is $\Qq$-Fano by Proposition~\ref{prop:klt-3}, and $\alpha(X)=\frac{\theta}{2}$ by Proposition~\ref{prop:theta-3}, that is,
$$
\alpha(X)=\frac{7}{10}\in \left(\frac{2}{3},\frac{3}{4}\right).
$$
By \eqref{eq:alpha-delta} and $\delta(X)\leq\delta_p(X)=\frac{14}{15}$, we obtain
$$
\delta(X)=\frac{14}{15}.
$$
Hence $X$ is K-unstable by Theorem~\ref{thm:FL-criterion}.
\end{proof}

\begin{proof}[Proof of Theorem~\ref{thm:main}]
For $n=2$, $n=3$, and $n\geq 4$, Theorem~\ref{thm:main} follows from Theorems~\ref{thm:main-2}, \ref{thm:main-3}, and~\ref{thm:main-ge4}, respectively.
\end{proof}


\begin{thebibliography}{Fuj19a}

\bibitem[BJ20]{BJ20} H.~Blum and M.~Jonsson, \textit{Thresholds, valuations, and K-stability}, Adv. Math. \textbf{365} (2020), Paper No. 107062.

\bibitem[Che08]{Che08} I.~Cheltsov, \textit{Log canonical thresholds of del Pezzo surfaces}, Geom. Funct. Anal. \textbf{18} (2008), no.~4, 1118--1144.

\bibitem[Che09]{Che09} I.~Cheltsov, \textit{On singular cubic surfaces}, Asian J. Math. \textbf{13} (2009), no.~2, 191--214.

\bibitem[CK14]{CK14} I.~Cheltsov and D.~Kosta, \textit{Computing $\alpha$-invariants of singular del Pezzo surfaces}, J. Geom. Anal. \textbf{24} (2014), no.~2, 798--842.

\bibitem[CPS10]{CPS10} I.~Cheltsov, J.~Park, and C.~Shramov, \textit{Exceptional del Pezzo hypersurfaces}, J. Geom. Anal. \textbf{20} (2010), no.~4, 787--816.

\bibitem[CR15]{CR15} I.~A.~Cheltsov and Y.~A.~Rubinstein, \textit{Asymptotically log Fano varieties}, Adv. Math. \textbf{285} (2015), 1241--1300.

\bibitem[DK01]{DK01} J.-P.~Demailly and J.~Koll\'ar, \textit{Semi-continuity of complex singularity exponents and K\"ahler--Einstein metrics on Fano orbifolds}, Ann. Sci. \'Ecole Norm. Sup. (4) \textbf{34} (2001), no.~4, 525--556.

\bibitem[Fuj19a]{Fuj19a} K.~Fujita, \textit{K-stability of Fano manifolds with not small alpha invariants}, J. Inst. Math. Jussieu \textbf{18} (2019), no.~3, 519--530.

\bibitem[Fuj19b]{Fuj19b} K.~Fujita, \textit{Uniform K-stability and plt blowups of log Fano pairs}, Kyoto J. Math. \textbf{59} (2019), no.~2, 399--418.

\bibitem[Fuj19c]{Fuj19c} K.~Fujita, \textit{A valuative criterion for uniform K-stability of $\mathbb Q$-Fano varieties}, J. Reine Angew. Math. \textbf{751} (2019), 309--338.

\bibitem[FO18]{FO18} K.~Fujita and Y.~Odaka, \textit{On the K-stability of Fano varieties and anticanonical divisors}, Tohoku Math. J. (2) \textbf{70} (2018), no.~4, 511--521.

\bibitem[HJL22]{HJL22} J.~Han, C.~Jiang, and Y.~Luo, \textit{Shokurov's conjecture on conic bundles with canonical singularities}, Forum Math. Sigma \textbf{10} (2022), Paper No. e38.

\bibitem[IF00]{IF00} A.~R.~Iano-Fletcher, \textit{Working with weighted complete intersections}, in: \textit{Explicit birational geometry of 3-folds}, London Math. Soc. Lecture Note Ser. \textbf{281}, Cambridge Univ. Press, Cambridge (2000), pp.~101--173.

\bibitem[Jia17]{Jia17} C.~Jiang, \textit{K-semistable Fano manifolds with the smallest alpha invariant}, Internat. J. Math. \textbf{28} (2017), no.~6, Paper No. 1750044.

\bibitem[Kaw07]{Kaw07} M.~Kawakita, \textit{Inversion of adjunction on log canonicity}, Invent. Math. \textbf{167} (2007), no.~1, 129--133.

\bibitem[KP15]{KP15} I.-K.~Kim and J.~Park, \textit{Log canonical thresholds of complete intersection log del Pezzo surfaces}, Proc. Edinb. Math. Soc. (2) \textbf{58} (2015), no.~2, 445--483.

\bibitem[Kol97]{Kol97} J.~Koll\'ar, \textit{Singularities of pairs}, in: \textit{Algebraic geometry---Santa Cruz 1995}, Proc. Sympos. Pure Math. \textbf{62}, Part~1, Amer. Math. Soc., Providence, RI (1997), pp.~221--287.

\bibitem[Kol13]{Kol13} J.~Koll\'ar, \textit{Singularities of the minimal model program}, Cambridge Tracts in Math. \textbf{200}, Cambridge Univ. Press, Cambridge (2013).

\bibitem[Li17]{Li17} C.~Li, \textit{K-semistability is equivariant volume minimization}, Duke Math. J. \textbf{166} (2017), no.~16, 3147--3218.

\bibitem[LZ26]{LZ26} J.~Liu and Z.~Zhu, \textit{K-polystable toric Fano varieties with small alpha invariants}, arXiv:2607.04005.

\bibitem[LXZ22]{LXZ22} Y.~Liu, C.~Xu, and Z.~Zhuang, \textit{Finite generation for valuations computing stability thresholds and applications to K-stability}, Ann. of Math. (2) \textbf{196} (2022), no.~2, 507--566.

\bibitem[LZ22]{LZ22} Y.~Liu and Z.~Zhuang, \textit{On the sharpness of Tian's criterion for K-stability}, Nagoya Math. J. \textbf{245} (2022), 41--73.

\bibitem[OS12]{OS12} Y.~Odaka and Y.~Sano, \textit{Alpha invariant and K-stability of $\mathbb{Q}$-Fano varieties}, Adv. Math. \textbf{229} (2012), no.~5, 2818--2834.

\bibitem[ST24]{ST24} T.~Sano and L.~Tasin, \textit{On K-stability of Fano weighted hypersurfaces}, Algebr. Geom. \textbf{11} (2024), no.~2, 296--317.

\bibitem[Tia87]{Tia87} G.~Tian, \textit{On K\"ahler--Einstein metrics on certain K\"ahler manifolds with $C_1(M)>0$}, Invent. Math. \textbf{89} (1987), no.~2, 225--246.

\bibitem[Wu26]{Wu26} X.~Wu, \textit{The alpha spectrum of K-polystable toric $\mathbb{Q}$-Fano varieties}, arXiv:2608.14115.

\end{thebibliography}
\end{document}